\documentclass[11pt,a4paper]{article}
\usepackage[margin=28mm]{geometry}
\usepackage[T1]{fontenc}
\usepackage{lmodern}
\usepackage{amsmath,amssymb,amsthm}
\usepackage{microtype}
\usepackage{needspace}
\usepackage{tikz}
\usepackage{float}
\usepackage[font=small,labelsep=quad,skip=4pt]{caption}
\numberwithin{equation}{section}
\newtheoremstyle{ramsey}{9pt plus 2pt minus 1pt}{6pt plus 1pt minus 1pt}
  {\normalfont}{}{\bfseries}{.}{.6em}{}
\theoremstyle{ramsey}
\newtheorem{defn}{Definition}[section]
\newtheorem{prop}[defn]{Proposition}
\newtheorem{lem}[defn]{Lemma}
\newtheorem{thm}[defn]{Theorem}
\newtheorem{cor}[defn]{Corollary}
\newtheoremstyle{introconjecture}{8pt plus 2pt minus 1pt}{5pt plus 1pt minus 1pt}
  {\normalfont}{}{\normalfont}{.}{.6em}{}
\theoremstyle{introconjecture}
\newtheorem{conj}[defn]{Conjecture}
\theoremstyle{ramsey}
\newcommand{\E}{\mathbb E}
\newcommand{\Prb}{\mathbb P}
\newcommand{\ind}{\mathbf 1}
\newcommand{\linehead}[1]{\par\smallskip\Needspace{4\baselineskip}\noindent\textbf{#1.}\enspace\ignorespaces}
\usepackage[unicode,hidelinks,bookmarksnumbered,pdfusetitle]{hyperref}
\title{Folding Theory and Two Ramsey Problems}
\DeclareRobustCommand{\AuthorContacts}{%
  Corresponding author\par
  \noindent\hspace*{1.8em}\begin{tabular}[t]{@{}l@{\quad}l@{\quad}l@{}}
    \textit{E-mail addresses} & \href{mailto:nuoyoushi@gmail.com}{nuoyoushi@gmail.com} & (Shi)\\
             & \href{mailto:chenyun2602@xsyu.edu.cn}{chenyun2602@xsyu.edu.cn} & (Yun)\\
             & \href{mailto:xuanlma@xsyu.edu.cn}{xuanlma@xsyu.edu.cn} & (Ma)
  \end{tabular}}
\author{Shi Chen, Yun Chen and Xuanlong Ma\thanks{\AuthorContacts}}
\date{}
\hypersetup{pdfauthor={Shi Chen, Yun Chen, Xuanlong Ma}}

\makeatletter
\renewcommand{\@maketitle}{%
  \begingroup
    \centering
    {\Large\bfseries\@title\par}
    \vspace{.65em}
    {\large\@author\par}
    \vspace{.34em}
    {\itshape School of Science, Xi'an Petroleum University, Xi'an 710065, P.~R.~China\par}
  \endgroup
  \vspace{.25em}}
\makeatother

\begin{document}

\maketitle

\begin{abstract}
We introduce folding theory, a new method for studying monochromatic embeddings.
We fold the target graph step by step and then restore it in reverse order, using the number of extensions at each step to study the existence and number of monochromatic embeddings.

As a first application, we prove that for any fixed number of colours $r\geq 2$ and any sequence of positive integers $t=t(n)$, the ordered Ramsey number of the $t$-th power $P_n^t$ of a monotone path satisfies
\[
 R_{<}^{r}(P_n^t)=n^{r+o(1)}
 \quad\Longleftrightarrow\quad t=o(\log n).
\]
Here $R_{<}^{r}$ denotes the $r$-colour ordered Ramsey number.
In particular, for fixed $t$, this result proves the multicolour conjecture of Girão, B.~Janzer and O.~Janzer on the ordered Ramsey numbers of powers of paths.

As a second application, we group vertices into layers by degree and use simultaneous recovery to prove that the two-colour Ramsey multiplicity constant of any graph $G$ with $E\geq 2$ edges and degeneracy $d$ satisfies
\[
 C(G)\geq 2^{-O\left(E\left(\log E+\log^2(2+d)\right)\right)}.
\]
Since $d\leq E$, we can combine this estimate with the random colouring bound $C(G)\leq 2^{1-E}$ to obtain, uniformly over all graphs $G$ with $E$ edges as $E\to\infty$,
\[
 C(G)=2^{-E^{1+o(1)}},
\]
thereby proving Fox's conjecture on two-colour Ramsey multiplicity.
\end{abstract}

\begingroup
\makeatletter
\renewcommand\section{\@startsection{section}{1}{\z@}%
  {-3ex \@plus -1ex \@minus -.2ex}{1.7ex \@plus .2ex}%
  {\normalfont\Large\mdseries\raggedright}}
\renewcommand\subsection{\@startsection{subsection}{2}{\z@}%
  {-2.7ex \@plus -.8ex \@minus -.2ex}{1.2ex \@plus .2ex}%
  {\normalfont\large\mdseries\raggedright}}
\makeatother
\section{Introduction}\label{sec:introduction}

On a transparent sheet of paper, draw two triangles $uvx$ and $uvy$ sharing an edge, with $x$ and $y$ symmetric about the line $uv$.
Fold the paper along the common edge $uv$ so that $x$ falls on $y$ and the edges $ux$ and $vx$ coincide with $uy$ and $vy$, respectively.
Looking through the paper, we see just one triangle.

Unfolding the paper along the crease recovers the original graph.
If we first embed the visible triangle in another graph, can we still unfold it there?

Consider a complete graph whose edges are coloured red or blue, and suppose we have found a red triangle $abc$ for $uvy$.
To unfold it into two red triangles sharing an edge, we must keep the images of $u,v,y$ fixed and find a new image for $x$.
The right-hand side of Figure~\ref{fig:fold} shows all the red edges of a complete graph on five vertices, with solid lines for the chosen triangle and dashed lines for the other red edges.

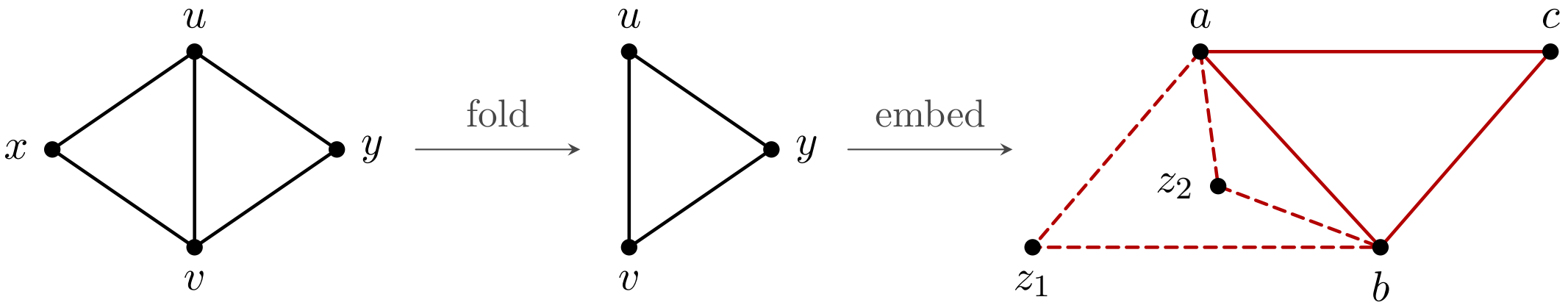
\begin{figure}[H]
\centering
\begin{tikzpicture}[x=1cm,y=1cm,line cap=round,line join=round,
   pt/.style={circle,fill=black,inner sep=0pt,minimum size=4.2pt},
   edge/.style={line width=.86pt}, move/.style={->,>=stealth,thin,black!72},
   extra/.style={edge,draw=red!70!black,dash pattern=on 3pt off 2pt}]
  \coordinate (u) at (0,.88); \coordinate (v) at (0,-.88);
  \coordinate (x) at (-1.28,0); \coordinate (y) at (1.28,0);
  \draw[edge] (x)--(u)--(y)--(v)--cycle (u)--(v);
  \foreach \p/\d in {u/above,v/below,x/left,y/right}
    \node[pt,label=\d:{$\p$}] at (\p) {};
  \draw[move] (1.99,0)--(3.47,0) node[midway,above=2pt,font=\small]{fold};
  \coordinate (U) at (3.91,.88); \coordinate (V) at (3.91,-.88);
  \coordinate (Y) at (5.19,0);
  \draw[edge] (U)--(V)--(Y)--cycle;
  \foreach \p/\q/\d in {U/u/above,V/v/below,Y/y/right}
    \node[pt,label=\d:{$\q$}] at (\p) {};
  \draw[move] (5.88,0)--(7.36,0) node[midway,above=2pt,font=\small]{embed};
  \coordinate (a) at (9.05,.88); \coordinate (b) at (10.67,-.88);
  \coordinate (c) at (12.2,.88);
  \coordinate (z1) at (7.54,-.88); \coordinate (z2) at (9.21,-.33);
  \draw[extra] (a)--(z1)--(b) (a)--(z2)--(b);
  \draw[edge,red!70!black] (a)--(b)--(c)--cycle;
  \foreach \p/\d in {a/above,b/below,c/above}
    \node[pt,label=\d:{$\p$}] at (\p) {};
  \node[pt,label=below:{$z_1$}] at (z1) {};
  \node[pt,label=left:{$z_2$}] at (z2) {};
\end{tikzpicture}
\caption{Folding and embedding two triangles sharing an edge}\label{fig:fold}
\end{figure}

If we map $u,v,y$ to $a,b,c$, respectively, we can map $x$ to either $z_1$ or $z_2$.
If we map $u,v,y$ to $b,c,a$, respectively, then $y$ already occupies $a$, the only common red neighbour of $b,c$, leaving no possible image for $x$.
Thus, even for the same red triangle, whether we can unfold it depends on which edge corresponds to the crease $uv$.

Now impose the orders $x<u<v<y$ and $z_1<a<z_2<b<c$.
If we again map $u,v,y$ to $a,b,c$, respectively, only one of the two choices preserves the order, namely mapping $x$ to $z_1$.

This example motivates our folding method.
We fold away parts of the target graph one at a time, embed what remains in the coloured complete graph, and then restore the original graph in the reverse order of the folds.
Each choice of an image for a vertex may affect the choices available at later steps.
How should we choose the initial embedding so that we can complete the restoration?
If we have many choices, how many distinct monochromatic embeddings can we obtain in the end?

We pursue these two questions in Ramsey theory.
For ordered Ramsey numbers of powers of paths, we need to find vertices in prescribed positions that join two shorter powers of paths.
For two-colour Ramsey multiplicity, we need to estimate the proportion of all copies that are monochromatic.
Section~\ref{sec:preliminaries} gives the counting principles for folding and restoration, and Sections~\ref{sec:ordered} and~\ref{sec:fox} prove the two results described below.

\Needspace{7\baselineskip}
\subsection{Ordered Ramsey numbers of powers of paths}\label{intro:paths}

With the four vertices of our example in the order $x<u<v<y$, the union of the two triangles is the square of the monotone path $xuvy$.
Fix a red edge $ab$ with $a<b$ as the middle edge.
To obtain such a red path square, we need one common red neighbour of $a,b$ to the left of $a$ and another to the right of $b$.
However many common red neighbours there are, we cannot unfold along this edge if either side is empty.

Let $P_n$ be the monotone path with vertices in the order $1<\cdots<n$.
Its $t$-th power $P_n^t$ retains this order, with vertices $i<j$ adjacent if and only if $j-i\le t$.
Write $R_{<}^{r}(P_n^t)$ for the least positive integer $N$ such that every $r$-colouring of the edges of the ordered complete graph $K_N$ contains an order-preserving monochromatic copy of $P_n^t$.

In 2017, Conlon, Fox, Lee and Sudakov~\cite[p.~355]{CFLS} observed that extending the classical argument of Erdős and Szekeres on monotone subsequences to $r$ colours gives
\[
 R_{<}^{r}(P_n)=(n-1)^r+1.
\]
Since $P_n$ is an ordered subgraph of $P_n^t$, this also gives a lower bound for every $t\ge1$.
Does joining every pair of vertices at distance at most $t$ along the path raise the growth exponent of the ordered Ramsey number above $r$?

For two colours, Gishboliner, Jin and Sudakov~\cite[Theorem~1.3]{GJS} proved in 2024 that
\[
 R_{<}^{2}(P_n^t)=O_t(n^{4t-2}).
\]
In their 2026 paper, Girão, B.~Janzer and O.~Janzer~\cite[Theorem~1.1]{GJJ} proved that for every positive integer $t$ and every $\varepsilon>0$,
\[
 R_{<}^{2}(P_n^t)=O_{t,\varepsilon}(n^{4+\varepsilon}).
\]
The exponent of $n$ in this upper bound is independent of $t$.
In~\cite[Problem~4.1]{GJJ} they asked whether, for each fixed positive integer $t$,
\[
 R_{<}^{2}(P_n^t)=n^{2+o(1)}.
\]
\Needspace{7\baselineskip}
In his preprint~\cite[Theorem~1]{Le}, Le reports that for each fixed positive integer $t$ and every $\varepsilon>0$,
\[
 R_{<}^{2}(P_n^t)=O_{t,\varepsilon}(n^{2+\varepsilon}).
\]
In his \href{https://github.com/linh-math-proofs/girao-janzer-janzer-2401-02360-p41\#notes}{public statement}, Le acknowledges substantial assistance from AI language models in proof search, computational verification, Lean formalization and exposition.

For several colours, Girão et al.~\cite[Theorem~4.2]{GJJ} proved that there is an absolute constant $C$ such that for all integers $r\ge2$ and $t\ge1$,
\[
 R_{<}^{r}(P_n^t)=O_{r,t}(n^{Cr\log r}).
\]
Girão, B.~Janzer and O.~Janzer made the following conjecture~\cite[Conjecture~4.4]{GJJ}.

\begin{conj}\label{conj:paths}
For all fixed integers $r\ge2$ and $t\ge1$, as $n\to\infty$,
\[
 R_{<}^{r}(P_n^t)=O_{r,t}(n^{O(r)}).
\]
\end{conj}

The implicit constants in these upper bounds may all depend on $t$.
If the power $t$ may grow with $n$, how fast can $t$ grow while the power of the path retains the growth exponent of the original path?

All logarithms in this paper are to base $2$.
In Theorem~\ref{ord:main} we prove that for each fixed integer $r\ge2$ and every sequence of positive integers $t=t(n)$, as $n\to\infty$,
\[
 R_{<}^{r}(P_n^t)=n^{r+o(1)}
 \quad\Longleftrightarrow\quad t=o(\log n).
\]
More precisely, there are constants $c_r,C_r>0$ depending only on $r$ such that for all integers $1\le t<n$,
\[
 c_r n^r r^{t/4}\le R_{<}^{r}(P_n^t)
 \le n^r 2^{C_r\left(t+t^{1/3}(\log n)^{2/3}\right)}.
\]
For fixed $t$, Theorem~\ref{ord:main} gives the $n^{2+o(1)}$ bound sought in~\cite[Problem~4.1]{GJJ} for two colours and proves Conjecture~\ref{conj:paths} for several colours.
For example, when $t=\lfloor\sqrt{\log n}\rfloor$, the power tends to infinity while the growth exponent remains $r+o(1)$.
When $t$ has order $\log n$, the lower bound shows that the exponent exceeds $r$ by at least a positive constant.

Draw a monotone path on paper with its vertices in order from left to right.
If necessary, extend the path until its number of vertices is a multiple of $t$, then divide it into blocks of $t$ consecutive vertices.
In the $t$-th power of the path, each block is a clique on $t$ vertices.
Following the idea of Girão et al.~\cite[Section~2]{GJJ}, we add the missing edges between consecutive blocks so that each pair of consecutive blocks forms a clique on $2t$ vertices.
There are no edges between non-consecutive blocks, so embedding such a sequence of cliques suffices to obtain the original power of the path.

Take any four consecutive blocks and denote them from left to right by $A,L,R,B$.
Folding the two middle blocks $L,R$ in that order leaves a left segment ending in $A$ and a right segment starting with $B$.
Suppose we have found red embeddings of the two segments in a coloured complete graph.
To unfold the original graph, we must insert two red $t$-cliques between the images of $A$ and $B$ so that the four cliques occur in order from left to right and all edges between consecutive cliques are red.

When embedding the left segment, we reserve a set of vertices to the right of the image of $A$, each joined by red edges to every vertex of that image.
When embedding the right segment, we reserve a similar set to the left of the image of $B$.
We first choose a red $t$-clique from the second set as the image of $R$ so that it has sufficiently many common red neighbours to its left in the first set.
If these common neighbours contain a red $t$-clique, we can use it to restore $L$ and join the two segments.
Lemma~\ref{ord:bridge} estimates the number of ways to choose such a pair of cliques.
Repeating this procedure gives a longer power of a path from several shorter ones.

\Needspace{7\baselineskip}
\subsection{Fox's conjecture on two-colour Ramsey multiplicity}\label{intro:fox}

For the two-colour problem in Section~\ref{intro:paths}, Le~\cite[proof of Proposition~2]{Le} uses induction on the total number of blocks required in red and blue.
We use dependent random choice to estimate the number of pairs of cliques available when restoring two adjacent blocks, then reduce the clique size or the number of blocks required, one colour at a time.
One suitable pair of cliques suffices to join the two segments, whereas in the multiplicity problem we use the number of choices at each step to estimate the total number of monochromatic embeddings.

Return to the two triangles in Figure~\ref{fig:fold} and drop the order requirement on the vertices.
Fix a red edge $ab$ in the coloured complete graph and map the endpoints $u,v$ of the common edge $uv$ to $a,b$, respectively.
If $a,b$ have $k$ common red neighbours, there are $k$ choices for the image of $y$.
Once we have chosen the image of $y$, there are $k-1$ choices left for the image of $x$.
Thus there are $k(k-1)$ red embeddings with the prescribed images of the endpoints.
Summing over all ordered pairs $(a,b)$ for which $ab$ is red gives the total number of red embeddings of this graph.

For a given graph $G$ and all sufficiently large $N$, Ramsey's theorem guarantees a monochromatic copy of $G$ in every red-blue edge-colouring of $K_N$.
What proportion of all copies of $G$ in $K_N$ must be monochromatic?
Write $C(G;N)$ for the minimum of this proportion over all red-blue edge-colourings and call the limit
\[
 C(G)=\lim_{N\to\infty}C(G;N)
\]
the two-colour Ramsey multiplicity constant of $G$.

Suppose that $G$ has $E\ge2$ edges.
Colour each edge independently, choosing red or blue with equal probability.
A given copy of $G$ is monochromatic with probability $2^{1-E}$, so linearity of expectation gives
\[
 C(G)\le 2^{1-E}.
\]
Burr and Rosta~\cite{BR} conjectured that every graph attains this upper bound.
Sidorenko~\cite{Sid} disproved the conjecture by showing that the inequality is strict for a triangle with a pendant edge.
Thomason~\cite{Thom} showed that the inequality is also strict for the complete graph $K_4$.
For an account of the development of this problem, see the survey of Conlon, Fox and Sudakov~\cite[Section~2.6]{Fox}.

\Needspace{23\baselineskip}
How far below the random colouring bound can the multiplicity constant fall?
In 2008, Fox~\cite[Theorem~1.1]{Fox08} proved that there are graphs $G_E$ with $E$ edges for which
\[
 C(G_E)\le E^{-E/2+o(E)}.
\]

We use the construction and colouring of Fox~\cite[Lemma~2.1 and the proof of Theorem~1.1]{Fox08} with the following choice of clique size.
For sufficiently large $E$, put
\[
 s=\left\lfloor\frac{\sqrt E}{\log E}\right\rfloor.
\]
Form $G_E$ by attaching a path of length $E-\binom{s}{2}$ to one vertex of $K_s$.
Partition the vertices of $K_N$ as evenly as possible into $s-1$ classes, colouring edges within classes red and edges between classes blue.
With only $s-1$ classes, the blue graph contains no $K_s$ and hence no $G_E$.
Since $G_E$ is connected, every red copy of $G_E$ must lie entirely in one class.
In this way, a clique containing only a small fraction of the vertices determines where the entire long path can lie.
Write $v=|V(G_E)|=s+E-\binom{s}{2}$ and let $N\to\infty$ with $E$ fixed, so that the proportion of copies lying entirely in one class tends to $(s-1)^{1-v}$.
Now let $E\to\infty$ and use $v=E+o(E)$ and $\log(s-1)=(1/2+o(1))\log E$ to obtain
\[
 C(G_E)\le (s-1)^{1-v}=E^{-E/2+o(E)}.
\]

Fox made the following conjecture~\cite[Conjecture~1.2]{Fox08}.

\begin{conj}\label{conj:fox}
For every $\varepsilon>0$ and all sufficiently large $E$, every graph $G$ with $E$ edges satisfies
\[
 C(G)\ge 2^{-E^{1+\varepsilon}}.
\]
\end{conj}

Conlon, Fox and Sudakov included this conjecture in their 2015 survey~\cite[Conjecture~2.29]{Fox}.
In 2020 they proved in~\cite[Theorem~6.1]{CFS20} that every graph $G$ with $E$ edges satisfies
\[
 C(G)\ge 2^{-O(E^{4/3}\log^2 E)}.
\]

In Theorem~\ref{fx:16} we estimate the number of monochromatic embeddings in a finite complete graph and deduce Theorem~\ref{fx:17}.
If $G$ has $E\ge2$ edges and degeneracy $d$, then
\[
 C(G)\ge 2^{-O\left(E\left(\log E+\log^2(2+d)\right)\right)}.
\]
Since $d\le E$, we obtain, uniformly over all graphs with $E$ edges,
\[
 C(G)\ge 2^{-O(E\log^2 E)},
\]
which proves Conjecture~\ref{conj:fox}.
Thus the maximum of $\log(1/C(G))$ over all graphs with $E$ edges is at least $(1/2+o(1))E\log E$ and at most $O(E\log^2 E)$, leaving a gap of at most a logarithmic factor.

\Needspace{31\baselineskip}
Why count according to the individual vertex degrees?
In 2026, Draganić and Sudakov~\cite[Theorem~1.8]{DS} proved that every graph $G$ on $v$ vertices with maximum degree $\Delta$ satisfies
\[
 C(G)\ge 2^{-16v\Delta}.
\]
In the graph $G_E$ above, the vertex where the path meets the clique has degree $s$, the other clique vertices have degree $s-1$, and every vertex outside the clique has degree at most $2$.
As $E\to\infty$, the proportion of vertices outside the clique tends to $1$, yet $v\Delta$ still has order $E^{3/2}/\log E$.
If we can bound the contribution of each vertex to the exponent in terms of its own degree, we can use
\[
 \sum_{x\in V(G)}\deg_G(x)=2E
\]
to express the bound in terms of the number of edges in place of the number of vertices and the maximum degree.

To do this, we keep one vertex of maximum degree, fold the remaining non-isolated vertices in layers of increasing degree in the original graph, and then restore them in reverse order.
During restoration, each time the upper bound on the degrees in a layer halves, the number of partial embeddings extended simultaneously doubles.
The number of available images for the same vertex can vary greatly among these partial embeddings.
Theorem~\ref{sync} in Section~\ref{sec:preliminaries} lets us estimate the number of full embeddings using the geometric mean of these numbers of choices and then sum the contributions according to the vertex degrees in the original graph to obtain the bound above.

\Needspace{7\baselineskip}
\subsection{Counting extensions for non-trivial folded subgraphs}\label{intro:outlook}

In our opening example, once the images of $u,v,y$ are fixed, counting the remaining common red neighbours that meet the requirements gives the number of extensions.
In Section~\ref{sec:ordered}, to restore a $t$-clique we must also examine the edges among the common neighbours, since every pair of the chosen $t$ vertices must be joined by an edge of the prescribed colour.

When the folded subgraph is non-trivial, we expect its internal structure and its isomorphic copies in the remaining graph to exhibit richer combinatorial properties.
One question for further study is how to use these properties to sharpen estimates for the number of extensions and apply folding to a wider class of graphs.

\endgroup
\clearpage

\section{Preliminaries}\label{sec:preliminaries}

\begin{defn}\label{fold}
Let $J$ be a graph with specified order relations on its vertex set $V(J)$.
Write $x\prec y$ if vertex $x$ is explicitly required to precede vertex $y$.
Take a non-empty vertex set $D\subseteq V(J)$ and let $J'=J-D$.
If $J'$ contains a subgraph isomorphic to $J[D]$, we call the operation of deleting $D$ from $J$ and recording all edges and order relations with at least one endpoint in $D$ a \emph{fold}.
We call $J[D]$ the \emph{folded subgraph} and $J'$ the \emph{remaining graph}.
We allow $J[D]\cong K_1$, in which case the isomorphism condition holds whenever the remaining graph is non-empty.
The remaining graph retains only those edges and explicit order relations whose endpoints both lie in $V(J')$.
The vertices of the remaining graph that occur in the recorded edges or order relations form the \emph{boundary} of the fold, given by
\[
 A=\{y\in V(J'):\exists x\in D,\ (xy\in E(J))\lor(x\prec y)\lor(y\prec x)\}.
\]
\end{defn}

Fix an edge-colouring $\zeta$ of $K_N$ and a colour $c$, where $V(K_N)=[N]=\{1,\ldots,N\}$.
Write $\mathcal I_c(J)$ for the set of all embeddings of $J$ in colour $c$, that is, the injections $\varphi:V(J)\hookrightarrow[N]$ satisfying
\[
 xy\in E(J)\ \Longrightarrow\ \zeta(\varphi(x)\varphi(y))=c,\qquad
 x\prec y\ \Longrightarrow\ \varphi(x)<\varphi(y).
\]
We count maps, so a graph with no vertices has just one embedding, the empty map.

\Needspace{7\baselineskip}
\begin{defn}\label{def:extension}
Fold $J$ along $D$ to obtain the remaining graph $J'=J-D$ and fix an embedding $\varphi\in\mathcal I_c(J')$ in colour $c$ on the vertex set $V(J')$.
In an extension, the image $\varphi(x)$ of every $x\in V(J')$ remains fixed.
Write $\operatorname{im}\varphi=\varphi(V(J'))$ for the image of $\varphi$.
Map the vertices of the folded subgraph $J[D]$ outside this set so that the combined map is an embedding of $J$ in colour $c$.
The set of all such maps on $D$ is the \emph{extension set}
\begin{equation}\label{extensions}
 \mathcal E_D^c(\varphi)=
 \{\psi:D\hookrightarrow[N]\setminus\operatorname{im}\varphi:
       \varphi\cup\psi\in\mathcal I_c(J)\}.
\end{equation}
We call each such $\psi$ an \emph{extension} and write $|\mathcal E_D^c(\varphi)|$ for the \emph{number of extensions}.
The fold is \emph{recoverable} for $\varphi$ if there is at least one extension.
\end{defn}

By the definition of the boundary, to decide whether an injection $\psi:D\hookrightarrow[N]\setminus\operatorname{im}\varphi$ is an extension, we need only check the edges and order relations within $D$ and between $D$ and the boundary $A$.

For example, fold the path $xyz$ along $D=\{y\}$, with $x\prec y$ and $y\prec z$ as the only prescribed order relations.
If $\varphi(x)=a$ and $\varphi(z)=b$, the possible images of $y$ are precisely the common neighbours $v$ of $a$ and $b$ in colour $c$ with $a<v<b$.

For $M,K>0$, consider a set $\Phi\subseteq\mathcal I_c(J')$ of embeddings of the remaining graph satisfying the following inequalities.
\begin{equation}\label{MK}
 |\Phi|\ge M,\qquad
 |\mathcal E_D^c(\varphi)|\ge K\quad(\varphi\in\Phi).
\end{equation}

\Needspace{8\baselineskip}
\begin{thm}\label{fiber}
For every fold $J'=J-D$, we have
\begin{equation}\label{disjoint}
 |\mathcal I_c(J)|=\sum_{\varphi\in\mathcal I_c(J')}|\mathcal E_D^c(\varphi)|.
\end{equation}
In particular, if there are at least $M$ embeddings of the remaining graph and each of these embeddings admits at least $K$ extensions, then $|\mathcal I_c(J)|\ge MK$.

We call the graph left after successive folds the \emph{root graph} and denote it by $J_0$.
Starting with an embedding of $J_0$, extend it to the original graph one step at a time in the reverse order of the folds, passing through the graphs
\[
 J_0\subset J_1\subset\cdots\subset J_b=J,\qquad J_{i-1}=J_i-D_i\quad(1\le i\le b).
\]
At step $i$, we extend an embedding of $J_{i-1}$ to $J_i$ by choosing an image for each vertex of the folded subgraph $J_i[D_i]$.
For $0\le i\le b$, let $\Phi_i\subseteq\mathcal I_c(J_i)$.
For $K_1,\ldots,K_b>0$, if $|\Phi_0|\ge M$ and, for each $1\le i\le b$, each map in $\Phi_{i-1}$ extends to at least $K_i$ maps in $\Phi_i$, then
\begin{equation}\label{product}
 |\mathcal I_c(J)|\ge|\Phi_b|\ge M\prod_{i=1}^{b}K_i.
\end{equation}
\end{thm}
\begin{proof}
Each $F\in\mathcal I_c(J)$ uniquely determines the embedding $\varphi=F|_{V(J')}$ of the remaining graph and its extension $\psi=F|_D$, and conversely their union recovers $F$.
Grouping by $\varphi$ gives~\eqref{disjoint}, and summing only over $\Phi$ in~\eqref{MK} gives the lower bound $MK$.

We now prove~\eqref{product}.
Fix $1\le i\le b$ and, for each $\varphi\in\Phi_{i-1}$, count only the extensions that give embeddings in $\Phi_i$.
By hypothesis, there are at least $K_i$ such extensions.
Two distinct extensions of the same $\varphi$ differ in the image of at least one vertex of $D_i$ and thus give distinct embeddings.
Moreover, each $F\in\Phi_i$ has a unique restriction to $V(J_{i-1})$, so two different embeddings of the remaining graph cannot extend to the same $F$.
It follows that
\[
 |\Phi_i|\ge
 \sum_{\varphi\in\Phi_{i-1}}
 \bigl|\{F\in\Phi_i:F|_{V(J_{i-1})}=\varphi\}\bigr|
 \ge K_i|\Phi_{i-1}|.
\]
Iterating for $i=1,\ldots,b$ and using $|\Phi_0|\ge M$ and $\Phi_b\subseteq\mathcal I_c(J)$ gives
\[
 |\mathcal I_c(J)|\ge|\Phi_b|
 \ge|\Phi_0|\prod_{i=1}^b K_i
 \ge M\prod_{i=1}^b K_i.\qedhere
\]
\end{proof}

In~\eqref{MK} we may choose a colour $c(\varphi)$ separately for each $\varphi$ and still obtain at least $MK$ monochromatic embeddings, provided that $\varphi$ and all the extensions we count for it use this colour.
Indeed, distinct maps on the remaining graph give distinct full embeddings.

When the number of extensions is difficult to compute directly, we can estimate it by a random experiment.
If a trial succeeds with probability $p$, gives one full embedding on success and yields any specified embedding with probability at most $q>0$, then summing these probabilities shows that there are at least $p/q$ distinct full embeddings.
For each folded subgraph we choose several maps simultaneously, then take one from each set of maps and combine them with the embedding of the root graph.

We next construct a random experiment.
Let $J_0$ be a root graph obtained by successive folds of $J$, and fix an embedding $\varphi_0$ of $J_0$.
The sets $D$ removed by these folds partition the $n$ vertices of $V(J)\setminus V(J_0)$.
The root graph and this partition are fixed in advance.
We may choose the order of restoration one step at a time based on the outcomes so far.
For each $D$, prescribe in advance the number $b_D\ge1$ of maps to be chosen.
We may sample auxiliary random variables at the start of the trial for use in later steps.
At each step, choose an unprocessed set $D$ such that the subgraph of $J$ induced by the root vertices and the vertices already restored contains a subgraph isomorphic to $J[D]$.
If this step fails, the trial ends.
Otherwise we choose $b_D$ maps $\psi_{D,u}:D\to[N]$ simultaneously, one for each $u\in[b_D]$.
Let $S$ be the event that all folded subgraphs are processed successfully, and put $p=\mathbb P(S)$.
If the trial succeeds, deleting the sets $D$ in the reverse order of restoration gives a valid sequence of folds.

Let $\mathcal H$ denote all information available after choosing the folded subgraph $J[D]$ and before sampling these maps.
For each $u$ and each map $\psi:D\to[N]$, use $\mathcal H$ to choose a number $a_{D,u}(\psi)>0$ such that
\begin{equation}\label{coordinate}
 \mathbb P(\psi_{D,u}=\psi\mid\mathcal H)\le a_{D,u}(\psi)^{-1}.
\end{equation}
If the step fails, the event $\psi_{D,u}=\psi$ is taken to be false for every $\psi$.
On a successful step, write $a_{D,u}=a_{D,u}(\psi_{D,u})$.

Independently of the entire trial, draw a collection of indices $U=(U_D)_D$, with each $U_D$ uniform on $[b_D]$ and with possible dependence between the indices of different folded subgraphs.
For each folded subgraph $J[D]$, take the map with index $U_D$ and require that on success, for every value of $U$ of positive probability, the resulting map
\[
 F_U=\varphi_0\cup\bigcup_D\psi_{D,U_D}
\]
belongs to a prescribed family $\mathcal F$ of full embeddings.
We call this selection rule \emph{simultaneous recovery}.
Throughout this paper, all products involving the indicator of the success event are taken to be zero when the trial fails.

\Needspace{10\baselineskip}
\begin{thm}\label{sync}
If every successful trial satisfies
\begin{equation}\label{budget}
 \sum_D\frac{1}{b_D}\log_2
 \frac{N^{b_D|D|}}{\prod_{u=1}^{b_D}a_{D,u}}\le L,
\end{equation}
then the number of distinct full embeddings satisfies
\begin{equation}\label{count}
 |\mathcal F|\ge pN^n2^{-L}.
\end{equation}
\end{thm}
\begin{proof}
Fix a possible index vector $U=u$ and an embedding $F\in\mathcal F$.
Since $U$ is independent of the experiment, the conditional bound~\eqref{coordinate} still holds.
When processing the folded subgraph $J[D]$, set
\[
 X_D=a_{D,u_D}(F|_D)\,\mathbf 1_{\{\psi_{D,u_D}=F|_D\}}.
\]
Here $\mathbf 1_B$ denotes the indicator of an event $B$.
The indicator in this formula equals $1$ if this step succeeds and the map with index $u_D$ agrees with $F$ at every vertex of $D$, and equals $0$ otherwise.
By~\eqref{coordinate}, we have $\mathbb E[X_D\mid\mathcal H]\le1$.
If the trial stops early, set the factors for all unprocessed folded subgraphs equal to $1$.
On the event $\{S,\,F_u=F\}$, each $X_D$ equals $a_{D,u_D}$.
At each step $\mathcal H$ determines the product of the preceding factors, so iterating conditional expectations gives
\[
 \mathbb E\!\left[\mathbf 1_{\{S,\,F_u=F\}}\prod_D a_{D,u_D}\right]
 \le\mathbb E\!\left[\prod_D X_D\right]\le1.
\]
With the indices fixed, each successful trial yields exactly one embedding, so summing over $F\in\mathcal F$ and then averaging over the indices gives
\begin{equation}\label{readsum}
 |\mathcal F|\ge\mathbb E\!\left[\mathbf 1_S\prod_D a_{D,U_D}\right].
\end{equation}

Now fix a successful trial and average only over $U$.
Since the indices for each folded subgraph are equally likely, the weighted arithmetic--geometric mean inequality and~\eqref{budget} give
\[
 \mathbb E_U\!\left[\prod_D a_{D,U_D}\right]
 \ge 2^{\mathbb E_U\left[\sum_D\log_2 a_{D,U_D}\right]}
 =\prod_D\left(\prod_{u=1}^{b_D}a_{D,u}\right)^{1/b_D}
 \ge N^n2^{-L}.
\]
To substitute this bound into~\eqref{readsum}, first average over the indices $U$ and then over the outcomes of the trial.
For each successful trial, the average of the product $\prod_D a_{D,U_D}$ over the indices $U$ is at least $N^n2^{-L}$.
If the trial fails, $\mathbf 1_S=0$.
Hence
\[
 |\mathcal F|
 \ge \mathbb E\!\left[\mathbf 1_S\,
       \mathbb E_U\!\left[\prod_D a_{D,U_D}\right]\right]
 \ge N^n2^{-L}\mathbb E[\mathbf 1_S].
\]
By the definition of an indicator, $\mathbb E[\mathbf 1_S]=\mathbb P(S)=p$.
Thus $|\mathcal F|\ge pN^n2^{-L}$, which proves the assertion.
\end{proof}

Under the hypotheses of Theorem~\ref{fiber}, fix $\varphi_0\in\Phi_0$ and set $b_{D_i}=1$.
At step $i$, choose uniformly among the at least $K_i$ extensions that give an embedding in $\Phi_i$.
Thus we may take $a_{D_i,1}(\psi)=K_i$ in~\eqref{coordinate}.
In Theorem~\ref{sync}, let $\mathcal F$ consist of the embeddings in $\Phi_b$ extending $\varphi_0$ and take
\[
 p=1,\qquad L=\sum_{i=1}^{b}\log_2\frac{N^{|D_i|}}{K_i}.
\]
Since $n=\sum_i|D_i|$, inequality~\eqref{count} gives $|\mathcal F|\ge N^n2^{-L}=\prod_i K_i$.
Summing over $\Phi_0$ counts each full embedding at most once, so $|\Phi_0|\ge M$ gives~\eqref{product}.

For example, suppose that only $x,y,z$ remain to be embedded.
Represent the embedding process by a perfect binary tree of depth $2$ whose root represents the embedding $\varphi_0$.
Each of the two children of the root chooses images for $x,y$, and each of the four leaves retains its parent's choices and chooses an image for $z$.
Each new vertex forms a folded subgraph on its own, so $b_{\{x\}}=b_{\{y\}}=2$ and $b_{\{z\}}=4$.
Independently of the trial, choose a leaf uniformly at random and take the images of the three vertices along the path from the root to that leaf.
The path visits each child of the root with probability $1/2$ and ends at each leaf with probability $1/4$.
The requirements for simultaneous recovery hold if every path gives an embedding in $\mathcal F$ whenever the trial succeeds.

\clearpage
\section{Application I\quad Ordered Ramsey numbers of\texorpdfstring{\\}{ }powers of monotone paths}\label{sec:ordered}

Let $P_n$ be the monotone path on $[n]$ with only the order relations $i\prec i+1$ for $1\le i<n$ explicitly specified.
For a positive integer $t$, the $t$th power $P_n^t$ of the path retains these order relations and has edge set
\[
 E(P_n^t)=\{ij:1\le i<j\le n,\ j-i\le t\}.
\]
Let $\zeta$ be an $r$-edge-colouring of $K_N$.
We say that $\zeta$ contains a monochromatic $P_n^t$ if $\mathcal I_c(P_n^t)\ne\varnothing$ for some $c\in[r]$, that is, if we can choose $v_1<\cdots<v_n$ such that $\zeta(v_iv_j)=c$ for every edge $ij\in E(P_n^t)$.
Let $R_{<}^{r}(P_n^t)$ be the least positive integer $N$ for which every $r$-edge-colouring of $K_N$ contains a monochromatic $P_n^t$.

We focus on the case $t=o(n)$, that is, $t/n\to0$ as $n\to\infty$.

\Needspace{7\baselineskip}
\begin{thm}\label{ord:main}
For each integer $r\ge2$, there are constants $c_r,C_r>0$ such that for all integers $1\le t<n$,
\begin{equation}\label{ord:bound}
 c_r n^r r^{t/4}\le R_{<}^{r}(P_n^t)
 \le n^r 2^{C_r\left(t+t^{1/3}(\log n)^{2/3}\right)}.
\end{equation}
In particular, for fixed $r\ge2$ and any sequence of positive integers $t=t(n)$, as $n\to\infty$ we have
\begin{equation}\label{ord:iff}
 R_{<}^{r}(P_n^t)=n^{r+o(1)}
 \quad\Longleftrightarrow\quad t=o(\log n).
\end{equation}
\end{thm}

For $r=2$ and fixed $t$, \eqref{ord:iff} gives the $n^{2+o(1)}$ bound asked for by Girão, B.~Janzer and O.~Janzer in~\cite[Problem~4.1]{GJJ}.
For fixed $r,t$, \eqref{ord:bound} also gives an upper bound of $O_{r,t}(n^{r+1})$, proving Conjecture~\ref{conj:paths}.

\Needspace{7\baselineskip}
\subsection{How to fold a power of a path}\label{ord:fold}

We use the partition into blocks from~\cite[Section~2]{GJJ}.
For $h\ge3$, partition the vertices of $P_{ht}^t$ in order into $h$ blocks
\[
 D_k=\{(k-1)t+1,\ldots,kt\}\qquad(1\le k\le h).
\]
Any two vertices in the same block are at distance at most $t-1$ on the original path, so each block forms a $K_t$.
List the vertices of two consecutive blocks $D_k,D_{k+1}$ in order as $x_1,\ldots,x_t$ and $y_1,\ldots,y_t$, respectively.
It takes $t-i+j$ steps to go from $x_i$ to $y_j$ along the original path, so
\[
 x_iy_j\in E(P_{ht}^t)\quad\Longleftrightarrow\quad j\le i.
\]
For each pair of consecutive blocks, add all edges $x_iy_j$ with $i<j$ and denote the resulting graph by $J$.
In $J$, any two consecutive blocks form a $K_{2t}$, and there are no edges between nonconsecutive blocks.
Every monochromatic embedding of $J$ gives a copy of $P_{ht}^t$ in the same colour.

Fix a colour $c$ and choose all cliques in the subgraph of colour $c$.
Write $N_c^-(v)$ and $N_c^+(v)$ for the sets of vertices to the left and right of $v$, respectively, that are joined to $v$ by edges of colour $c$.
For nonempty sets $S,S'$, write $S<S'$ if $\max S<\min S'$.

Take an internal block $D=D_j$ with $1<j<h$.
Since $J[D]$ and every remaining block in $J-D$ are copies of $K_t$, we can fold $J$ along $D$.
The recorded edges and order relations impose conditions only on the two blocks adjacent to $D$ in the original graph.
Every vertex of these two blocks has a neighbour in $D$, so by Definition~\ref{fold} the boundary is $A=D_{j-1}\cup D_{j+1}$.

Given an embedding $\varphi\in\mathcal I_c(J-D)$ of the remaining graph, let $L$ be a $t$-clique and let $\psi:D\to L$ be a bijection that preserves the order relations.
In other words, when the vertices of $D$ and $L$ are listed in increasing order, $\psi$ maps the $i$th vertex of $D$ to the $i$th vertex of $L$.
For any vertex set $B$ of the remaining graph, write $\varphi(B)=\{\varphi(x):x\in B\}$ for the image of $B$ under $\varphi$.
In particular, $\operatorname{im}\varphi=\varphi(V(J-D))$ is the set of all vertices already used by the embedding of the remaining graph.
By Definition~\ref{def:extension},
\begin{equation}\label{ord:recover}
 \psi\in\mathcal E_D^c(\varphi)
 \quad\Longleftrightarrow\quad
 \begin{cases}
 \varphi(D_{j-1})<L<\varphi(D_{j+1}),\\
 \zeta(xy)=c\quad(x\in L,\ y\in\varphi(A)).
 \end{cases}
\end{equation}
Indeed, after folding along $D$, the order relations between consecutive vertices on each side remain in force.
Thus the image of every vertex on the left is at most $\max\varphi(D_{j-1})$, and the image of every vertex on the right is at least $\min\varphi(D_{j+1})$.
If $L$ lies between the images of the two adjacent blocks, that is, if $\varphi(D_{j-1})<L<\varphi(D_{j+1})$, then $L\cap\operatorname{im}\varphi=\varnothing$.
In this case $\varphi\cup\psi$ is an injection that preserves all the order relations.
Since $L$ is a clique of colour $c$, if all edges between $L$ and $\varphi(A)=\varphi(D_{j-1})\cup\varphi(D_{j+1})$ also have colour $c$, then $\varphi\cup\psi$ maps every edge of $J$ to an edge of colour $c$, so $\psi$ is an extension of $\varphi$.
Conversely, every extension must preserve the order relations between $D$ and its two adjacent blocks and map every edge between $D$ and $A$ to an edge of colour $c$, so both conditions in~\eqref{ord:recover} are necessary.

We would like to use one power of a path to recover another.
To do so, we reserve a set of vertices at each end of each path power and choose cliques from these sets when we recover the two adjacent blocks.
Take $0<q\le\rho<1/4$.

\par\smallskip\Needspace{9\baselineskip}
\noindent\refstepcounter{equation}\label{ord:chains}%
\textbf{Time condition~(\theequation).}\enspace
Choose $h\ge3$ non-empty subsets of $[N]$
\[
 S_1<\cdots<S_h.
\]
We call these non-empty subsets \emph{blocks}.
All edges between any two consecutive blocks have colour $c$.
Each internal block is a $t$-clique of colour $c$.
For each $i\in\{1,h\}$, every subset of $S_i$ of size at least $q^2|S_i|$ contains a $K_t$ of colour $c$.

Write $Q_{\ge a}$ for a sequence of blocks satisfying the Time condition~\eqref{ord:chains} with $h\ge a$.
Choosing a $t$-clique from each end block and keeping the internal blocks gives an embedding of $J$ in colour $c$.

\Needspace{7\baselineskip}
\subsection{Restoring two consecutive blocks}

Let $S$ be the last block of the first sequence and $T_1$ the first block of the second.
We want to choose a clique $L$ in $S$ and a clique $R$ in $T_1$ so that $L<R$ and every edge between the two cliques has colour $c$.
We first choose $R$ with sufficiently many common left neighbours in $S$ and then choose $L$ among these neighbours.

Fix an integer $N_*\ge2$ and a real number $0<\rho<1/4$, and put
\begin{equation}\label{ord:drcpar}
 u=\log(4/\rho),\qquad
 d=\left\lceil\sqrt{t\log N_*/u}\right\rceil,\qquad
 q=2^{-2ud}.
\end{equation}
Then $0<q\le\rho$.
Throughout the following lemmas, assume $N\le N_*$.
Dependent random choice gives the following result.

\Needspace{7\baselineskip}
\begin{lem}\label{ord:drc}
Let $U,V$ be nonempty subsets of the vertex set $[N]=\{1,\ldots,N\}$, and let $\mathcal A\subseteq U\times V$ satisfy $|\mathcal A|\ge\rho|U||V|$.
We can choose $U'\subseteq U$ with $|U'|\ge2q|U|$ such that for every $t$-element set $B\subseteq U'$ there are at least $q|V|$ vertices $y\in V$ satisfying $B\times\{y\}\subseteq\mathcal A$.
\end{lem}
\begin{proof}
Take disjoint copies of $U$ and $V$ as the two parts of a bipartite graph with edge set $\mathcal A$.
By~\eqref{ord:drcpar}, we have $d\ge1$, $ud^2\ge t\log N_*$ and $2^{-u}=\rho/4$.
Hence
\[
 \begin{aligned}
 \binom{|U|}{t}q^d
 &\le N_*^t 2^{-2ud^2}
 \le 2^{-ud^2}\\
 &\le 2^{-ud}=(\rho/4)^d
 \le \frac{\rho^d|U|}{2}.
 \end{aligned}
\]
Also, $q=(\rho/4)^{2d}\le(\rho/4)^d\le\rho^d/4$.
By Conlon, Fox and Sudakov~\cite[Lemma~2.1]{CFS}, there exists $U'\subseteq U$ such that
\[
 |U'|\ge\frac{\rho^d|U|}{2}\ge2q|U|,
\]
and every set of $t$ vertices in $U'$ has at least $q|V|$ common neighbours in $V$.
\end{proof}

\Needspace{11\baselineskip}
Following the method used in~\cite[proof of Lemma~2.1]{GJJ} to join two powers of paths, we estimate how many pairs of cliques $(L,R)$ can restore the two consecutive blocks.

\begin{lem}\label{ord:bridge}
Suppose that each of the two sequences $S_1<\cdots<S_{h-1}<S$ and $T_1<T_2<\cdots<T_{h'}$ satisfies the Time condition~\eqref{ord:chains}.
We impose no order between the two sequences, and $S$ and $T_1$ may intersect.
If
\begin{equation}\label{ord:density}
 \sum_{y\in T_1}|N_c^-(y)\cap S|\ge\rho|S||T_1|,
\end{equation}
then there are at least $q(q-q^2)|T_1||S|$ pairs of $t$-cliques $(L,R)$ with $L\subseteq S$ and $R\subseteq T_1$ for which
\begin{equation}\label{ord:joined}
 S_1<\cdots<S_{h-1}<L<R<T_2<\cdots<T_{h'}
\end{equation}
is a sequence of $h+h'$ blocks satisfying the Time condition~\eqref{ord:chains}.
\end{lem}
\begin{proof}
In $T_1\times S$, take $\mathcal A=\{(y,w):w\in N_c^-(y)\}$.
By~\eqref{ord:density} and Lemma~\ref{ord:drc}, we can choose $T'\subseteq T_1$ with $|T'|\ge2q|T_1|$ so that for every $t$-element set $R\subseteq T'$ we have
\[
 W_R=S\cap\bigcap_{y\in R}N_c^-(y),\qquad |W_R|\ge q|S|,\qquad W_R<R.
\]

Repeatedly choose a $t$-clique $R$ in $T'$ and delete just one of its vertices, until the remaining vertices contain no $K_t$.
Each clique chosen is distinct, and by the condition on the first block $T_1$ fewer than $q^2|T_1|$ vertices remain.
Since $|T'|\ge2q|T_1|$, the number of choices for $R$ is at least
\[
 |T'|-q^2|T_1|\ge (2q-q^2)|T_1|\ge q|T_1|.
\]
For each $R$, the same procedure in $W_R$ and the condition on the last block $S$ give at least $|W_R|-q^2|S|\ge(q-q^2)|S|$ choices for $L$.

Since $L\subseteq W_R$, all edges between $L$ and $R$ have colour $c$, and
\[
 S_{h-1}<L<R<T_2.
\]
Thus $L$ and $R$ are disjoint even if $S$ and $T_1$ intersect.
Take the graph $J$ with $h+h'$ blocks from Section~\ref{ord:fold} and fold first along $D_h$ and then along $D_{h+1}$, retaining $J[D_1]\cong K_t$ after both folds.
Fix a $t$-clique in each of $S_1$ and $T_{h'}$ and use these cliques together with the original internal blocks of both sequences to embed the root graph $J_0=J-(D_h\cup D_{h+1})$ according to the order relations.
Since $S_{h-1}<T_2$, the images of the first $h-1$ blocks are disjoint from those of the last $h'-1$ blocks.

First restore $D_{h+1}$ by mapping it to $R$ in order.
Since $R\subseteq T_1$, all edges between $R$ and $T_2$ have colour $c$.
Next restore $D_h$ by mapping it to $L$ in order.
Since $L\subseteq S$, all edges between $L$ and $S_{h-1}$ also have colour $c$, so this gives an extension by~\eqref{ord:recover}.
Distinct choices of $R$ give distinct embeddings of the remaining graph, and for fixed $R$ distinct choices of $L$ give distinct extensions, so in~\eqref{MK} we may take
\begin{equation}\label{ord:MK}
 M=q|T_1|,\qquad K=(q-q^2)|S|.
\end{equation}
By~\eqref{product} in Theorem~\ref{fiber}, these two steps give at least $MK$ distinct embeddings, each uniquely determined by $(L,R)$.
Restore $S_1$ and $T_{h'}$ in place of the fixed cliques at the two ends.
Since $h,h'\ge3$, both end blocks and their adjacent blocks are unchanged, so the sequence in~\eqref{ord:joined} satisfies the Time condition~\eqref{ord:chains}.
\end{proof}

\Needspace{11\baselineskip}
\subsection{Recovery density and grouping vertices by order}

\begin{lem}\label{ord:group}
Let $k\ge2$ and $m\ge3$ be integers, and let $\delta>0$.
Here $k$ is an upper bound on the number of rounds of grouping, and $m$ is the minimum length of a local sequence of blocks chosen in each round.
If the graph contains no $Q_{\ge km}$ and every set of at least $\delta N$ vertices contains a $Q_{\ge m}$, then we can delete fewer than $k\delta N$ vertices and partition the remaining vertices into at most $k-1$ groups so that each group $Y$ satisfies
\begin{equation}\label{ord:sparse}
 |N_c^+(v)\cap Y|<\rho N\qquad(v\in Y).
\end{equation}
\end{lem}
\begin{proof}
Let $V_1=[N]$.
In each round $j=1,\ldots,k$, repeatedly choose a $Q_{\ge m}$ among the remaining vertices of $V_j$, recording the entire sequence and removing only its first block each time, until no $Q_{\ge m}$ remains.
Let $U_j$ be the union of the first blocks removed in this round.
These first blocks are pairwise disjoint, and the hypothesis gives $|V_j\setminus U_j|<\delta N$.
Set
\[
 V_{j+1}=\{v\in U_j:|N_c^+(v)\cap U_j|\ge\rho N\},
 \qquad Y_j=U_j\setminus V_{j+1}.
\]
For every $v\in Y_j$, since $Y_j\subseteq U_j$ and $v\notin V_{j+1}$, we have
\[
 |N_c^+(v)\cap Y_j|\le |N_c^+(v)\cap U_j|<\rho N.
\]

We prove by induction on $j$ that every first block removed in round $j$ can serve as the first block of a $Q_{\ge jm}$.
For $j=1$, take the original sequence recorded for that first block.
Let $2\le j\le k$ and suppose the claim holds for $j-1$.
Consider any sequence recorded in round $j$,
\[
 S_1<\cdots<S_h,\qquad h\ge m.
\]
Since $S_h\subseteq V_j$, the definition of $V_j$ gives every vertex of $S_h$ at least $\rho N$ right neighbours of colour $c$ in $U_{j-1}$.
Counting these edges first by their left endpoints and then by their right endpoints gives
\[
 \begin{aligned}
 \sum_{x\in S_h}|N_c^+(x)\cap U_{j-1}|
 &=\sum_{y\in U_{j-1}}|N_c^-(y)\cap S_h|\\
 &\ge \rho N|S_h|\ge\rho |U_{j-1}||S_h|.
 \end{aligned}
\]
Split the sum over $U_{j-1}$ according to the first blocks removed in round $j-1$.
Since these first blocks are pairwise disjoint and have union $U_{j-1}$, at least one of them, say $T_1$, satisfies
\[
 \sum_{y\in T_1}|N_c^-(y)\cap S_h|\ge\rho |S_h||T_1|.
\]
Otherwise, summing over all first blocks would give fewer than $\rho|S_h||U_{j-1}|$ edges, a contradiction.

By the induction hypothesis, there is a $Q_{\ge (j-1)m}$ with first block $T_1$, which we write as
\[
 T_1<\cdots<T_{h'},\qquad h'\ge(j-1)m.
\]
Taking $S=S_h$, we see that $S$ and $T_1$ satisfy~\eqref{ord:density}.
By Lemma~\ref{ord:bridge}, we can join these two sequences to obtain a sequence with first block $S_1$ and last block $T_{h'}$ whose length satisfies
\[
 h+h'\ge m+(j-1)m=jm.
\]
This gives a $Q_{\ge jm}$ with first block $S_1$, completing the induction.
If $U_k\ne\varnothing$, then at least one first block was removed in round $k$, giving a $Q_{\ge km}$ in the graph, a contradiction.
Thus $U_k=\varnothing$.
Each round partitions $V_j$ into the three pairwise disjoint sets $V_j\setminus U_j$, $Y_j$ and $V_{j+1}$.
Delete the sets $V_j\setminus U_j$ left over in each round. The total number of deleted vertices satisfies
\[
 \sum_{j=1}^k|V_j\setminus U_j|<k\delta N.
\]
The nonempty sets among $Y_1,\ldots,Y_{k-1}$ partition the remaining vertices, and every group satisfies~\eqref{ord:sparse}.
\end{proof}

\Needspace{7\baselineskip}
\begin{lem}\label{ord:short}
Let $a_0\ge3$ be an integer.
If the graph contains no $Q_{\ge a_0}$ and every set of at least $q^4N$ vertices contains a $K_t$, we can delete fewer than $\rho N$ vertices and partition the rest into at most $a_0-1$ groups so that each group $Y$ satisfies
\[
 |N_c^-(v)\cap Y|<\rho N\qquad(v\in Y).
\]
\end{lem}
\begin{proof}
Set $V_1=[N]$ and successively take
\[
 V_j=\{v\in[N]:|N_c^-(v)\cap V_{j-1}|\ge\rho N\}
 \qquad(2\le j\le a_0).
\]
Starting from $V_2\subseteq V_1$, induction gives $V_{j+1}\subseteq V_j$.
If $v\in V_j\setminus V_{j+1}$, then $v$ has fewer than $\rho N$ left neighbours in $V_j$.
It therefore suffices to prove $|V_{a_0}|<\rho N$, delete $V_{a_0}$ and take the differences $V_j\setminus V_{j+1}$ as the groups.

Suppose to the contrary that $|V_{a_0}|\ge\rho N$.
First choose sets from right to left, starting with $U_{a_0}=V_{a_0}$.
Once we have chosen $U_{j+1}\subseteq V_{j+1}$, each vertex of $U_{j+1}$ has at least $\rho N\ge\rho|V_j|$ left neighbours in $V_j$.
Apply Lemma~\ref{ord:drc} to the pairs $(x,y)$ in $V_j\times U_{j+1}$ with $y\in N_c^+(x)$ to obtain $U_j\subseteq V_j$ with $|U_j|\ge q|V_j|\ge q^2N$ and
\begin{equation}\label{ord:right}
 \left|U_{j+1}\cap\bigcap_{x\in L}N_c^+(x)\right|
 \ge q|U_{j+1}|\qquad (L\subseteq U_j,\ |L|=t).
\end{equation}
Do this for $j=a_0-1,\ldots,2$ in turn.
To ensure that the second block also has enough common left neighbours, apply Lemma~\ref{ord:drc} again to the pairs in $U_2\times V_1$ with $y\in N_c^-(x)$.
This gives $U'_2\subseteq U_2$ with $|U'_2|\ge q|U_2|\ge q^3N$ such that every $t$-element subset of $U'_2$ has at least $qN$ common left neighbours in $V_1$.

Now choose the internal blocks from left to right.
First take a $t$-clique in $U'_2$ as the second block.
For $2\le j\le a_0-2$, after choosing block $j$, take a $t$-clique in the common right neighbourhood given by~\eqref{ord:right} as block $j+1$.
At each step at least $q^3N\ge q^4N$ vertices are available, so the required clique exists.
When $a_0=3$, we need only choose the second block.

Take the common left neighbourhood of the second block in $V_1$ as the first block and the common right neighbourhood of block $a_0-1$ in $U_{a_0}$ as the last block.
Their sizes are at least $qN$ and $q|U_{a_0}|\ge q^2N$, respectively.
Any subset containing at least a fraction $q^2$ of either end block has at least $q^4N$ vertices and hence contains a $K_t$.
This gives a $Q_{\ge a_0}$, a contradiction.
\end{proof}

For any group $Y$ obtained in Lemma~\ref{ord:group} or Lemma~\ref{ord:short}, let $e_c(X)$ count the edges of colour $c$ inside $X\subseteq Y$.
Summing the numbers of right neighbours or of left neighbours within $X$ counts each edge of colour $c$ exactly once.
Thus both partitions give
\begin{equation}\label{ord:edges}
 e_c(X)\le\rho N|X|\qquad(X\subseteq Y).
\end{equation}

\Needspace{7\baselineskip}
\subsection{Reducing the clique size or block count one colour at a time}

Fix integers $r\ge2$, $t\ge1$ and $N_*\ge2$ and a real number $0<\varepsilon\le1$, and put
\begin{equation}\label{ord:par}
 p=1+\varepsilon,\qquad k=\lceil(16r)^{1/\varepsilon}\rceil,\qquad
 a_0=3k,\qquad \rho=(16r a_0^r)^{-1},
\end{equation}
Then determine $q$ from~\eqref{ord:drcpar}.
For each colour $c$, we seek either a $K_j$ or a $Q_{\ge a}$.
The integers $j$ and $a$ may depend on the colour.
In the two cases, respectively, set
\begin{equation}\label{ord:weights}
 b_c=
 \begin{cases}
 \rho^{-j}, & \text{if we seek } K_j,\quad 1\le j\le t,
 \\
 q^{-4}\rho^{-t}a^p, & \text{if we seek } Q_{\ge a},\quad a\ge3.
 \end{cases}
\end{equation}
Reducing the required number of blocks from $a$ to $m$ multiplies $b_c$ by $(m/a)^p$.
Asking instead for a single $K_t$ multiplies the original $b_c$ by $q^4/a^p$.
These two ratios determine the sizes of the vertex sets to which we can apply the preceding partition lemmas.

\Needspace{7\baselineskip}
\begin{prop}\label{ord:ind}
For each colour $c\in[r]$, specify the clique or sequence of blocks to be found and choose the corresponding $b_c$ as in~\eqref{ord:weights}.
If
\begin{equation}\label{ord:indpar}
 4a_0^r\prod_{c=1}^r b_c\le N\le N_*,
\end{equation}
then in every $r$-edge-colouring of $K_N$ some colour $c$ contains the required clique or sequence of blocks.
\end{prop}
\begin{proof}
Suppose there is a counterexample satisfying~\eqref{ord:indpar} and choose one minimising $\prod_c b_c$.
Since every $b_c$ is at least $1$ and $N_*$ is fixed, there are only finitely many choices for the required clique sizes and numbers of blocks.

Change only the requirement for colour $c$ so as to reduce $b_c$ to $b'_c$, and put $\gamma=b'_c/b_c$.
For any $U\subseteq[N]$ with $|U|\ge\gamma N$ we have
\[
 4a_0^r b'_c\prod_{i\ne c} b_i
 =\gamma\cdot4a_0^r\prod_{i=1}^r b_i
 \le\gamma N\le |U|\le N_*.
\]
Relabel the vertices of $U$ in their original order, keeping $N_*,\rho,q$ fixed.
The conditions on the end blocks involve only the colours of edges inside each block, so any blocks chosen in $U$ still satisfy the same requirements in the original graph.
By the minimality of the counterexample, some colour in $U$ meets its requirement after this change.
All other colours have unchanged requirements that already fail in the original graph, so only colour $c$ can meet the new requirement.

For each colour $c$ separately, we now delete at most $N/(4r)$ vertices and partition the rest into at most $a_0$ groups so that every subset $X$ of each group satisfies~\eqref{ord:edges}.

\linehead{Seeking a $K_j$}
In a counterexample we must have $j\ge2$.
Replacing $K_j$ by $K_{j-1}$ gives $\gamma=\rho$.
If a vertex has at least $\rho N$ neighbours in colour $c$, these neighbours contain a $K_{j-1}$ in colour $c$, and adding the vertex gives a $K_j$ in colour $c$, a contradiction.
Thus every vertex has degree less than $\rho N$ in colour $c$, so we may put all vertices in one group.

\linehead{Seeking a $Q_{\ge a}$ with $a>a_0$}
Put $m=\lceil a/k\rceil$, so that $3\le m<a$, $km\ge a$ and $m/a\le 2/k$.
Replacing $Q_{\ge a}$ by $Q_{\ge m}$ shows that every set of at least $(m/a)^pN$ vertices contains a $Q_{\ge m}$ in colour $c$.
Since $km\ge a$, the absence of a $Q_{\ge a}$ in this colour also rules out a $Q_{\ge km}$.
By Lemma~\ref{ord:group} with $\delta=(m/a)^p$, the remaining vertices can be partitioned into at most $k-1$ groups, with fewer than $k\delta N$ vertices deleted, where
\[
 k\delta N=k(m/a)^pN\le 2^{1+\varepsilon}k^{-\varepsilon}N\le N/(4r).
\]

\linehead{Seeking a $Q_{\ge a}$ with $3\le a\le a_0$}
Asking instead for a $K_t$ gives $\gamma=q^4/a^p\le q^4$.
Thus every set of at least $q^4N$ vertices contains a $K_t$ in colour $c$.
Since this colour contains no $Q_{\ge a}$, it contains no $Q_{\ge a_0}$ either.
Lemma~\ref{ord:short} gives at most $a_0-1$ groups and deletes fewer than $\rho N\le N/(4r)$ vertices.

Deleting the union of the sets removed for the individual colours leaves at least $3N/4$ vertices.
Place two vertices in the same class if they belong to the same group in every colour, giving at most $a_0^r$ classes.
Take a largest class $X$, so that $|X|\ge 3N/(4a_0^r)\ge3$.
Since $X$ lies in a single group for each colour, applying~\eqref{ord:edges} to each colour and summing gives
\[
 \frac{|X|^2}{4}\le\binom{|X|}{2}
 =\sum_{c=1}^r e_c(X)
 \le r\rho N|X|=\frac{N|X|}{16a_0^r}
 \le\frac{|X|^2}{12},
\]
a contradiction.
\end{proof}

\Needspace{7\baselineskip}
\subsection{Proof of Theorem~\ref{ord:main}}

\noindent
\textbf{Upper bound.}\quad Put $N_*=R_{<}^{r}(P_n^t)-1$.
The upper bound is immediate when $N_*=1$.
Suppose $N_*\ge2$ and fix an $r$-edge-colouring of $K_{N_*}$ with no monochromatic $P_n^t$.
Take $a=\max\{3,\lceil n/t\rceil\}$.
If some colour contains a $Q_{\ge a}$, choose a clique of order $t$ from each end block to obtain, together with the internal blocks, at least $at\ge n$ vertices.
The first $n$ vertices in order then give a $P_n^t$ in that colour, a contradiction.

For any $0<\varepsilon\le1$, take $N=N_*$ in Proposition~\ref{ord:ind} and require a $Q_{\ge a}$ in each colour.
Since no colour meets its requirement, the proposition gives
\begin{equation}\label{ord:upper}
 N_*<4a_0^r\bigl(q^{-4}\rho^{-t}a^{1+\varepsilon}\bigr)^r.
\end{equation}
Here $q$ depends on $N_*$.
Write $x=\log N_*$, $L=\log n$ and $b=t/\varepsilon$.
By our choice of parameters,
\[
 \log a_0=O_r(1/\varepsilon),\qquad
 u=O_r(1/\varepsilon),\qquad
 \log(1/q)=2ud\le2\sqrt{utx}+2u.
\]
Taking logarithms in~\eqref{ord:upper} and using $a\le2n$, we obtain
\[
 x\le r(1+\varepsilon)L+C\bigl(b+\sqrt{bx}\bigr),
\]
where $C$ depends only on $r$.
The inequality $C\sqrt{bx}\le(x+C^2b)/2$ gives $x=O_r(L+b)$.
Substituting this estimate for $x$ under the square root gives
\begin{equation}\label{ord:logbound}
 x\le rL+r\varepsilon L+O_r\!\left(t/\varepsilon+\sqrt{tL/\varepsilon}\right).
\end{equation}
Take $\varepsilon=\min\{1,(t/L)^{1/3}\}$.
If $t\le L$, then $\varepsilon L=\sqrt{tL/\varepsilon}=t^{1/3}L^{2/3}$ and $t/\varepsilon\le t^{1/3}L^{2/3}$.
If $t>L$, then $\varepsilon=1$ and the terms other than $rL$ on the right of~\eqref{ord:logbound} sum to $O_r(t)$.
Thus
\[
 \log N_*\le r\log n+O_r\!\left(t+t^{1/3}(\log n)^{2/3}\right).
\]
Since $R_{<}^{r}(P_n^t)=N_*+1\le2N_*$, this proves the upper bound in~\eqref{ord:bound}.

\smallskip\noindent
\textbf{Lower bound.}\quad Put $b_0=\lfloor(n-1)/t\rfloor$ and $s=\lfloor r^{(t-1)/2}\rfloor$.
Colour the edges of $K_s$ independently and uniformly at random, so that the expected number of monochromatic copies of $K_{t+1}$ is
\[
 \binom{s}{t+1}r^{1-\binom{t+1}{2}}
 \le\frac{r^{(1-t)/2}}{(t+1)!}<1.
\]
We may therefore fix a colouring with no monochromatic $K_{t+1}$.

List the vectors in $[b_0]^r$ in lexicographic order and replace each vector by an interval of $s$ consecutive vertices.
Use the colouring just chosen inside each interval.
Colour every edge between two distinct intervals by the index of the first coordinate in which the corresponding vectors differ.

Each time a monotone path of colour $c$ enters a new interval, the $c$th coordinate of the corresponding vector strictly increases, so the path meets at most $b_0$ intervals.
If the $t$th power of the path also has colour $c$, it uses at most $t$ vertices in each interval, since $t+1$ consecutive path vertices in one interval would form a $K_{t+1}$ of colour $c$.
Hence the path has at most $b_0t\le n-1$ vertices.

Since $n\le(b_0+1)t\le2b_0t$ and $s\ge r^{(t-1)/2}/2$, we have
\[
 R_{<}^{r}(P_n^t)>b_0^r s
 \ge n^r r^{t/4}\,\frac{r^{t/4-1/2}}{2(2t)^r}.
\]
For fixed $r$, the last fraction is positive for every positive integer $t$ and tends to infinity as $t\to\infty$.
Taking $c_r$ to be its infimum proves the lower bound.

\smallskip\noindent
\textbf{The equivalence.}\quad First suppose $1\le t<n$.
If $t=o(\log n)$, then $t+t^{1/3}(\log n)^{2/3}=o(\log n)$.
The two bounds in~\eqref{ord:bound} give $\log R_{<}^{r}(P_n^t)=r\log n+o(\log n)$.
Conversely, if this equality holds, the lower bound gives
\[
 0\le \tfrac14 t\log r
 \le\log R_{<}^{r}(P_n^t)-r\log n-\log c_r=o(\log n).
\]
Since $r\ge2$ is fixed, we have $t=o(\log n)$.

For any sequence of positive integers $t=t(n)$, put $T=\min\{t,n-1\}$, so that $P_n^t=P_n^T$.
Since $(n-1)/\log n\to\infty$, if $T=o(\log n)$ then $T=t$ for all sufficiently large $n$.
Thus $T=o(\log n)$ if and only if $t=o(\log n)$, and applying the preceding argument to $T$ proves~\eqref{ord:iff}.
\qed

\clearpage

\section{Application II\quad Fox's conjecture on\texorpdfstring{\\}{ }two-colour Ramsey multiplicity}\label{sec:fox}

Let $G$ be a finite simple graph with $v$ vertices and $E\ge2$ edges.
Write $d$ for the degeneracy of $G$, the maximum of the minimum degrees of its nonempty subgraphs.
Let $n\ge v$ and take $[n]=\{1,\ldots,n\}$ as the vertex set of $K_n$.
Fix a red--blue edge-colouring $\zeta$ of $K_n$ and let $Z_G(\zeta)$ denote the number of monochromatic embeddings of $G$.
Since $G$ has an edge, each monochromatic embedding has exactly one colour, so in the notation of Section~\ref{sec:preliminaries} we have
\[
 Z_G(\zeta)=|\mathcal I_{\mathrm{red}}(G)|+|\mathcal I_{\mathrm{blue}}(G)|.
\]

Each injection $f:V(G)\to[n]$ gives a copy $H$ with vertex set $f(V(G))$ and edge set $\{f(x)f(y):xy\in E(G)\}$.
Two copies on the same vertex set may have different edge sets.
For a fixed isomorphism $f:G\to H$, the injections giving $H$ are precisely the maps $f\circ\sigma$ as $\sigma$ ranges over the automorphism group of $G$.
Thus each copy occurs exactly $a(G)=|\operatorname{Aut}(G)|$ times among the $v!\binom nv$ injections.

Let $C(G;n)$ be the minimum proportion of monochromatic copies over all red--blue edge-colourings.
The preceding count gives
\begin{equation}\label{fx:eq1}
 C(G;n)
 =\min_{\zeta}\frac{Z_G(\zeta)/a(G)}{v!\binom nv/a(G)}
 =\min_{\zeta}\frac{Z_G(\zeta)}{v!\binom nv},
 \qquad C(G)=\lim_{n\to\infty}C(G;n).
\end{equation}
To see that the limit exists, let $v\le t\le n$, choose a $t$-set $T$ uniformly from $[n]$ and then choose an injection $V(G)\to T$ uniformly.
The image of each injection $V(G)\to[n]$ lies in exactly $\binom{n-v}{t-v}$ such sets, so all injections are equally likely.
Given $T$, the probability that the injection gives a monochromatic copy is at least $C(G;t)$.
Averaging over $T$ and then minimising over $\zeta$ gives $C(G;n)\ge C(G;t)$.
As $C(G;n)\le1$, the limit in~\eqref{fx:eq1} exists.
We call $C(G)$ the two-colour Ramsey multiplicity constant of $G$.

To prove Conjecture~\ref{conj:fox}, we first estimate the number of monochromatic embeddings in a finite complete graph.
Let $R(H,G)$ denote the least order of a complete graph in which every red--blue edge-colouring contains a red copy of $H$ or a blue copy of $G$, and put $R(G)=R(G,G)$.
Write
\begin{equation}\label{fx:eq2}
 g=\lceil\log(2E)\rceil,\qquad m=\log(2+d),\qquad \lambda=g+m^2.
\end{equation}

\Needspace{7\baselineskip}
\begin{thm}\label{fx:16}
Let $G$ be a graph on $v$ vertices with $E\ge2$ edges and degeneracy $d$.
For every integer $n\ge R(G)^{25000}$, every red--blue edge-colouring $\zeta$ of $K_n$ satisfies
\begin{equation}\label{fx:eq30}
 Z_G(\zeta)\ge v!\binom nv\,2^{-25001E\lambda}.
\end{equation}
Equivalently, the number of monochromatic copies of $G$ in $K_n$ is at least $\dfrac{v!}{a(G)}\binom nv\,2^{-25001E\lambda}$.
\end{thm}

\Needspace{7\baselineskip}
\begin{thm}\label{fx:17}
For any graph $G$ with $E\ge2$ edges and degeneracy $d$, we have
\begin{equation}\label{fx:eq32}
 2^{-25001E\left(\lceil\log(2E)\rceil+\log^2(2+d)\right)}
 \le C(G)\le 2^{1-E}.
\end{equation}
Consequently, for every $\varepsilon>0$ there exists $E_0$ depending only on $\varepsilon$ such that whenever $E\ge E_0$, every graph $G$ with $E$ edges satisfies $C(G)\ge2^{-E^{1+\varepsilon}}$.
In particular, as $E\to\infty$, we have $C(G)=2^{-E^{1+o(1)}}$ uniformly over all graphs with $E$ edges.
\end{thm}

We retain a vertex of maximum degree, group the other vertices into layers of increasing degree in the original graph and fold the vertices of each layer one at a time.
We first embed the root graph and then extend the embedding layer by layer in reverse order.
At each layer we make two copies of each partial embedding and choose images for the vertices of that layer separately in each copy.
For example, over two successive layers we choose an image twice for each vertex in the first layer and four times for each vertex in the second, so the corresponding logarithms in~\eqref{budget} are divided by $2$ and $4$, respectively.
In Section~\ref{fx:recover} we bound the probability of failure and, on success, give a lower bound on the product of the numbers of choices for each vertex.
In Section~\ref{fx:count} we use Theorem~\ref{sync} to deduce a lower bound on the number of extensions, and in Section~\ref{fx:sum} we sum over the degree layers.
\Needspace{6\baselineskip}
\subsection{Removing isolated vertices}\label{fx:isolates}

If $G$ has $q>0$ isolated vertices, fold these $q$ vertices one at a time and denote the resulting graph by $G'$.
Since $G$ has an edge, the remaining graph at each step contains a $K_1$, and each fold has empty boundary.
Given any injection $V(G')\to[n]$, we need only choose an ordered list of $q$ of the $n-v+q$ unused vertices as images of the $q$ isolated vertices.
Each injection has $q!\binom{n-v+q}{q}$ extensions, each preserving the colours of the edges.
Both the number of monochromatic embeddings and the total number of injections are multiplied by this factor, so
\[
 \frac{Z_G(\zeta)}{v!\binom nv}
 =\frac{Z_{G'}(\zeta)}{(v-q)!\binom n{v-q}}.
\]
Since $R(G')\le R(G)$ and deleting isolated vertices changes neither $E$ nor $d$, it suffices to prove Theorem~\ref{fx:16} for graphs without isolated vertices.
Henceforth assume that $G$ has no isolated vertices, so $v\le\sum_{x\in V(G)}\deg_G(x)=2E\le2^g$.
As $d\ge1$ and $g\ge2$, we have $\lambda>4$.
\Needspace{6\baselineskip}
\subsection{Folding in layers by degree in the original graph}\label{fx:fold}

Fix a vertex $x_0$ of maximum degree in $G$ and retain it throughout the folding process.
Group the remaining vertices into layers according to their degrees in the original graph.
For $0\le i\le g$, put
\[
 \begin{aligned}
 D_i&=2^i,\\
 V_i&=\{x\in V(G)\setminus\{x_0\}:D_i/2<\deg_G(x)\le D_i\},\\
 G_i&=G\Bigl[\{x_0\}\cup\bigcup_{j=i}^g V_j\Bigr].
 \end{aligned}
\]
Since $1\le\deg_G(x)\le2^g$, every vertex other than $x_0$ belongs to exactly one layer and $G_0=G$.
For $i<g$, fold the vertices of $V_i$ in $G_i$ one at a time to obtain $G_{i+1}$.
At each step the remaining graph contains the $K_1$ induced by $x_0$, so we may fold the vertices of a layer in any order.
When we fold a vertex $x$, its boundary consists precisely of the neighbours of $x$ in the graph remaining at that step.
If $V_i$ is empty, then $G_{i+1}=G_i$ and we keep the layer index.

Since $\deg_G(x)\le E\le2^{g-1}$, layer $g$ is empty and $V(G_g)=\{x_0\}$.
We stop folding no later than the first layer at which only $x_0$ remains, write $s$ for the stopping layer and $G_s$ for the root graph, and put $k=|V(G_s)|$.
If $k\ge2$, every root vertex other than $x_0$ has degree greater than $D_s/2$ in $G$, and the same bound holds for $x_0$ by maximality of its degree.
If $k=1$, then $G_0=G$ gives $s\ge1$, and $V_{s-1}\ne\varnothing$ since $G_{s-1}$ still has at least two vertices.
Taking $y\in V_{s-1}$, we have
\[
 \deg_G(x_0)\ge\deg_G(y)>D_{s-1}/2=D_s/4.
\]
Thus $D_s/2\le2\deg_G(x)$ for every root vertex $x$, while $D_i<2\deg_G(x)$ for every $x\in V_i$.
Summing over all vertices and applying the handshaking lemma gives
\begin{equation}\label{fx:eq8}
 \frac{kD_s}{2}+\sum_{i<s}D_i|V_i|\le 2\sum_{x\in V(G)}\deg_G(x)=4E.
\end{equation}
Thus, in bounding $\log(n^v/Z_G(\zeta))$, if each root vertex contributes at most $3125D_s\lambda$ and each $x\in V_i$ with $i<s$ contributes at most $6250D_i\lambda+1$, their total contribution is at most $25000E\lambda+v$.

Fix $n\ge R(G)^{25000}$ and a colouring $\zeta$.
Put $R=R(G)$ and $S=\log R$.
Every $R$-element set contains a monochromatic copy of $G$.
By~\cite[Lemma~3.1]{DS}, these monochromatic copies have at least $(n/R)^v$ distinct vertex sets.
Each such set is the image of at least one monochromatic embedding, so $Z_G(\zeta)\ge(n/R)^v$.
If $S\le\lambda$, then $vS\le2E\lambda$, whence
\[
 Z_G(\zeta)\ge n^v2^{-vS}\ge n^v2^{-2E\lambda}
 \ge v!\binom nv\,2^{-25001E\lambda}.
\]
We henceforth assume $S>\lambda$.

\Needspace{6\baselineskip}
\subsection{Choosing where to stop folding}\label{fx:stop}

To choose the root graph $G_s$, we first bound the layer $s$ at which we stop folding.
Let
\begin{equation}\label{fx:h}
 h=\min\{i\ge0:2^i\lambda\ge S\}
   =\lceil\log(S/\lambda)\rceil.
\end{equation}
Since $S>\lambda$ and $h$ is minimal, $D_{h-1}\lambda<S\le D_h\lambda$, so $S\le D_h\lambda<2S$.
The recurrence for clique Ramsey numbers
$R(K_a,K_b)\le R(K_{a-1},K_b)+R(K_a,K_{b-1})$ and the initial conditions $R(K_1,K_b)=R(K_a,K_1)=1$ give
$R\le R(K_v,K_v)\le\binom{2v-2}{v-1}\le4^v$.
Thus $S/\lambda\le 2v/\lambda\le 2^g$, so $h\le g$.

If at least $R$ vertices remain available at layer $h$, we can find a monochromatic copy of $G$ among them and restrict the embedding to $G_h$.
Before choosing the colour of the root embedding, at each layer we choose a red clique and then a blue clique in the common red neighbourhood of some of its vertices, leaving vertices that meet both adjacency requirements for the next layer up.
If we find too few cliques of one colour at layer $i$, we stop there and try to embed $G_i$ in the other colour.
We now estimate how many vertices we need if we stop early and how many remain after we choose the cliques.

\linehead{Degeneracy and off-diagonal Ramsey numbers}
For every integer $t\ge1$, we have
\begin{equation}\label{fx:asym}
 R(K_t,G)\le 2v(2d)^t.
\end{equation}
Indeed, repeatedly deleting a vertex of minimum degree in the current graph and reversing the resulting order gives a vertex ordering in which each vertex has at most $d$ earlier neighbours.
Suppose that every vertex in a set of size $W\ge2v$ has red degree less than $W/(2d)$ within the set.
At each step of embedding $G$ in this order, we exclude the red neighbourhoods of the images of the earlier neighbours, ruling out fewer than $d\cdot W/(2d)=W/2$ vertices.
After excluding at most $v-1$ previously used vertices, we can still choose an image, so there is a blue copy of $G$.
If there is no blue copy of $G$, start with $2v(2d)^t$ vertices, repeatedly choose a vertex of red degree at least $1/(2d)$ times the current number of vertices and keep only its red neighbours in the current set.
After $j<t$ choices, at least $2v(2d)^{t-j}\ge2v$ vertices remain, so we can make $t$ choices and obtain a red $K_t$.

\linehead{Choosing cliques and ordering their vertices}
We use the embedding method of Draganić and Sudakov~\cite[Sections 2 and 3.5]{DS}.
Fix a colour in a set of $W$ vertices and write $\rho_jW^j$ for the total number of orderings of the vertices of $j$-cliques of this colour, counting each clique $j!$ times.
Thus $0\le\rho_j\le1$, and we set $\rho_0=1$.

\Needspace{10\baselineskip}
Chen and Lin~\cite[proof of Lemma~2.1]{CL} also choose a suitable clique size by comparing the densities of cliques of different sizes.
We choose a clique size $j$ and bound the density ratio $\rho_{j-a}/\rho_j$ for all $0\le a\le j$ simultaneously, where $a$ is the number of vertices deleted.

\begin{lem}\label{fx:3}
Let $w,Q$ be positive integers, $t=2w$ and $B=2\lceil\log(2Q)\rceil+4$.
If $\rho_t\ge(2Q)^{-t}$ and $j\in\{0,\ldots,t\}$ is the least index maximising $\rho_j2^{Bj}$, then
\begin{equation}\label{fx:eq3}
 j>w,\qquad \rho_{j-a}/\rho_j\le 2^{Ba}\quad(0\le a\le j).
\end{equation}
If we choose a $j$-clique of this colour uniformly at random, order its vertices uniformly at random and let $Y$ be the common neighbourhood of the first $w$ vertices in this colour within the original set, then
\begin{equation}\label{fx:neigh}
 \Prb\bigl(|Y|<W2^{-B-3}\bigr)\le 1/8.
\end{equation}
\end{lem}
\begin{proof}
If $j\le w$, then $\rho_j2^{Bj}\le 2^{Bw}$.
But $B>2\log(2Q)$, so
$\rho_t2^{Bt}\ge 2^{t(B-\log(2Q))}>2^{Bw}$.
Hence $j>w$ and $\rho_j>0$.
The inequality $\rho_{j-a}2^{B(j-a)}\le\rho_j2^{Bj}$ gives~\eqref{fx:eq3}.
Since $j-1\ge w$, fixing the first $j-1$ vertices determines $Y$, and the last vertex must lie in $Y$.
If $|Y|<W2^{-B-3}$, there are fewer than $W2^{-B-3}$ choices for the last vertex.
There are at most $\rho_{j-1}W^{j-1}$ choices for the first $j-1$ vertices in order, so by~\eqref{fx:eq3} with $a=1$ the left-hand side of~\eqref{fx:neigh} is at most
\[
 \frac{\rho_{j-1}W^{j-1}\cdot W2^{-B-3}}{\rho_jW^j}\le 2^B2^{-B-3}=1/8.\qedhere
\]
\end{proof}

\Needspace{10\baselineskip}
We extend the counting argument for a single ordered clique in~\cite[proof of Lemma~2.2]{DS} to several independently chosen cliques.

\begin{lem}\label{fx:4}
Choose $b$ cliques independently and order their vertices as in Lemma~\ref{fx:3}, using parameters $W_u,B_u,j_u,\rho_{u,j}$ for the $u$th clique.
In each ordering, specify $a$ positions in advance and number them $1,\ldots,a$.
First fix the vertices in the unnumbered positions, then take the numbers in increasing order, specifying the $b$ vertices with the same number together, one in each clique.
If, for each $\ell$ and every choice of the vertices fixed so far, at most $H_\ell$ choices at step $\ell$ admit a completion for which the event $\mathcal A$ occurs, then
\begin{equation}\label{fx:eq4}
 \Prb(\mathcal A)\le
 \left(\prod_{\ell=1}^{a}H_\ell\right)
 \left(\prod_{u=1}^{b}\frac{2^{B_u}}{W_u}\right)^a .
\end{equation}
\end{lem}
\begin{proof}
In their original order, the vertices in the unnumbered positions of clique $u$ form an ordered $(j_u-a)$-clique, so these positions can be filled in at most $\rho_{u,j_u-a}W_u^{j_u-a}$ ways.
Once these positions are fixed, filling the others in numerical order gives at most $\prod_\ell H_\ell$ completions for which $\mathcal A$ occurs.
The ordered cliques are chosen independently and uniformly, so~\eqref{fx:eq3} gives
\[
 \Prb(\mathcal A)
 \le\left(\prod_\ell H_\ell\right)
    \prod_u\frac{\rho_{u,j_u-a}W_u^{j_u-a}}{\rho_{u,j_u}W_u^{j_u}}
 \le\left(\prod_\ell H_\ell\right)
    \left(\prod_u\frac{2^{B_u}}{W_u}\right)^a.\qedhere
\]
\end{proof}

\linehead{Bounding the number of layers}
We now bound $h$ in terms of the degeneracy $d$ so that we can use $hm\le13m^2$ when summing over the layers.
\Needspace{7\baselineskip}
\begin{lem}\label{fx:deg}
We have $h\le13m$.
\end{lem}
\begin{proof}
In the degeneracy order of $G$, each vertex has at most $d$ earlier neighbours, so greedy colouring uses at most $d+1$ colours.
Thus $\chi(G)\le d+1$, and applying Chen and Lin~\cite[Theorem~1.4 and its proof]{CL} with $C=18000$ gives
\[
 S=\log R(G)\le\log v+18000d(d+1)\le g+36000d^2.
\]
Since $\lambda=g+m^2>4$ and $d\ge1$, we have $S/\lambda\le1+9000d^2\le2^{14}d^2$.
By~\eqref{fx:h} and $m=\log(2+d)\ge\log 3>3/2$, we obtain
\[
 h=\lceil\log(S/\lambda)\rceil\le15+2\log d\le13m.\qedhere
\]
\end{proof}

\linehead{Choosing cliques and taking common neighbourhoods at each layer}
For $0\le i<h$, let
\[
 w_i=3D_i,\qquad t_i=2w_i,\qquad R_i=2v(2d)^{t_i},\qquad
 B_i=2\lceil\log(2R_i)\rceil+4.
\]
When restoring $V_i$, we match the first $w_i$ vertices of the chosen clique with the $w_i$ rounds in order.
If there are too few $t_i$-cliques of one colour, we sample $R_i$ vertices from the current set and use~\eqref{fx:asym} to look for a copy of $G$ in the other colour.
Taking $w=w_i$ and $Q=R_i$ in Lemma~\ref{fx:3} gives $B=B_i$.
Set $B_h=0$ and $C_{-1}=0$, and for $0\le i\le h$ define
\begin{equation}\label{fx:rec}
 C_i=2C_{i-1}+2B_i+10+S\ind_{\{i=h\}},
 \qquad \delta_i=2^{-C_i}.
\end{equation}
Here $\ind_{\{i=h\}}$ is $1$ if $i=h$ and $0$ otherwise, and we set $\delta_{-1}=1$.
We now construct a random trial at each layer, starting at layer $0$.
Each trial corresponds to a node, and we write $Y\subseteq[n]$ for the vertex set it leaves for the next layer up.
We distinguish three outcomes of a trial.
If the trial continues, $Y$ is nonempty.
If the trial stops, record the current set for use when embedding the root graph.
If we discard the trial, the node cannot serve as the root.

At layer $0$, take $U=[n]$.
If $i>0$, run independent trials at the two children in layer $i-1$ and intersect the sets $Y_1,Y_2$ they leave to obtain $U=Y_1\cap Y_2$.
If $|U|<n\delta_{i-1}^2/2$, discard the trial.
When $|U|\ge n\delta_{i-1}^2/2$, stop at this node and record $U$ if $|V(G_i)|=1$ or $i=h$.
In all remaining cases, consider red first and then blue.

For red, take $\mathcal W=U$, and for blue, take $\mathcal W$ to be the common red neighbourhood left by the preceding step.
Set $W=|\mathcal W|$ and compute $\rho_{t_i}$ for the current colour in $\mathcal W$.
If $\rho_{t_i}<(2R_i)^{-t_i}$, stop at this node and record $\mathcal W$ and the current colour.
Otherwise, choose a clique of this colour and order its vertices as in Lemma~\ref{fx:3}, then take the common neighbourhood of the first $w_i$ vertices in this colour within $\mathcal W$.
If this common neighbourhood has size less than $W2^{-B_i-3}$, discard the trial.

If both common neighbourhoods meet their respective size bounds, record the two cliques and their vertex orderings, let $Y$ be the common blue neighbourhood obtained in the second step and continue to the next layer up.
If the trial stops or is discarded, set $Y=\varnothing$.
Given any $U$ with $|U|\ge n\delta_{i-1}^2/2$, the probability of discarding the trial because the common red neighbourhood is too small is at most $1/8$ by~\eqref{fx:neigh}.
If we then choose a blue clique, the same estimate bounds the conditional probability of discarding the trial because its common blue neighbourhood is too small by $1/8$, given all previous choices.
Thus, given such a set $U$, the probability of discarding the trial is at most $1/4$.
If the trial continues, each step retains at least a fraction $2^{-B_i-3}$ of the current set, so
\begin{equation}\label{fx:retain}
 |Y|\ge |U|2^{-2B_i-6}.
\end{equation}
Moreover, each vertex in $Y$ is joined by red edges to the first $w_i$ vertices of the sampled red clique and by blue edges to the first $w_i$ vertices of the sampled blue clique.
Thus, during recovery we can use the red or the blue clique according to the colour of the root embedding.

\linehead{Bounding $C_i$}
For $j<h$, we have $\log R_j\le1+g+12D_jm$ since $t_j=6D_j$, $\log v\le g$ and $\log(2d)\le2m$.
Since $g\ge2$, we have $B_j\le8+2\log R_j\le7g+24D_jm$, so $2B_j+10\le19g+48D_jm$.
Dividing~\eqref{fx:rec} by $D_i=2^i$ and summing over the layers, we obtain from $B_h=0$ and $S/D_h\le\lambda$ in~\eqref{fx:h} that
\begin{align}
 \frac{C_i}{D_i}
 &=\sum_{j=0}^i\frac{2B_j+10}{2^j}+\ind_{\{i=h\}}\frac{S}{D_h}\notag\\
 &\le 19g\sum_{j\ge0}2^{-j}+48hm+\lambda
 \le 38g+624m^2+\lambda\le625\lambda .\label{fx:C}
\end{align}
Each $j<h$ contributes at most $48D_jm/2^j=48m$ to the terms involving $m$, so by Lemma~\ref{fx:deg} their sum is at most $48hm\le624m^2$.
Since $D_i\lambda\le D_h\lambda<2S$, we also have $C_i\le1250S$.
As $\log n\ge25000S\ge2C_i$ and $\log R_i\le B_i\le C_i$, we have $n2^{-C_i}\ge R_i$ for $i<h$.
For $i=h$, the bound $C_h\ge S=\log R$ likewise gives $n2^{-C_h}\ge R$.

\Needspace{7\baselineskip}
\begin{prop}\label{fx:stopprop}
Let $p_i$ be the probability that a trial at layer $i$ stops at its own node.
There exists $s\in\{0,\ldots,h\}$ such that $p_s\ge 2^{-C_s}$.
\end{prop}
\begin{proof}
Let $q_i=\E(|Y|/n)$, where trials that stop or are discarded contribute zero since $Y=\varnothing$.
Set $X=|U|/n$.
If $i>0$ and $q_{i-1}\ge\delta_{i-1}$, let $r_z$ be the probability that a given child leaves vertex $z$ for its parent.
The trials at the two children are independent and identically distributed, so $\Prb(z\in U)=r_z^2$, while $n^{-1}\sum_{z=1}^n r_z=q_{i-1}$.
Applying the Cauchy--Schwarz inequality to $r_1,\ldots,r_n$ gives
\begin{equation}\label{fx:inter}
 \E X=\frac1n\sum_{z=1}^n r_z^2
 \ge\left(\frac1n\sum_{z=1}^n r_z\right)^2
 =q_{i-1}^2\ge\delta_{i-1}^2 .
\end{equation}
For $i=0$, we have $X=1=\delta_{-1}^2$.

Let $A=\{X\ge\delta_{i-1}^2/2\}$.
By $X\ind_{A^c}\le\delta_{i-1}^2/2$ and~\eqref{fx:inter}, we have $\E[X\ind_A]=\E X-\E[X\ind_{A^c}]\ge\delta_{i-1}^2/2$.
Given any $U$ satisfying $A$, the probability that the trial is not discarded is at least $3/4$.
If the trial stops, $\ind_{\{\text{stop}\}}+|Y|/n=1$, and if it continues, $|Y|/n\ge X2^{-2B_i-6}$ by~\eqref{fx:retain}.
Since $X\le1$, whenever the trial is not discarded the quantity $\ind_{\{\text{stop}\}}+|Y|/n$ is at least $X2^{-2B_i-6}$, so taking expectations gives
\[
 p_i+q_i\ge \tfrac34\,2^{-2B_i-6}\E[X\ind_A]
 \ge\tfrac38\,2^{-2B_i-6}\delta_{i-1}^2\ge6\delta_i,
\]
The last step uses $\delta_i\le2^{-2B_i-10}\delta_{i-1}^2$ from~\eqref{fx:rec}.
If $p_i<\delta_i$ for every $i\le h$, applying the preceding bound successively from $i=0$ gives $q_i\ge6\delta_i-p_i>5\delta_i$.
But at layer $h$ the trial must stop or be discarded, so $q_h=0$, a contradiction.
\end{proof}

By Proposition~\ref{fx:stopprop}, we may take $s=\min\{0\le i\le h:p_i\ge2^{-C_i}\}$ and fix the root graph $G_s$.
If $s>0$, then $|V(G_{s-1})|\ge2$.
Otherwise the trial at either child would stop or be discarded, leaving the empty set in both cases, so the trial at layer $s$ would always be discarded, contrary to $p_s>0$.
Thus the chosen $s$ does not exceed the first layer at which only $x_0$ remains, so~\eqref{fx:eq8} applies.

Once $s$ is fixed, run a fresh independent trial at layer $s$ and take its node as the root.
For each $i>0$, the two children of a node at layer $i$ represent the two trials it uses at layer $i-1$, giving a perfect binary tree with leaves at layer $0$.

\Needspace{6\baselineskip}
\subsection{Embedding the root graph}\label{fx:root}

Before choosing images for the root graph, let $\Omega$ record the vertex sets used at each node, the cliques chosen and their vertex orderings, and whether the trial at each node stops, continues or is discarded.
Even if a trial is discarded, we record the cliques already sampled in that trial.
Let $\mathcal B$ be the event that the trial stops at the root, so $\Prb(\mathcal B)=p_s\ge2^{-C_s}$.
If $\mathcal B$ occurs, the trial at each non-root node continues to the next layer up and leaves a nonempty set of vertices for its parent.
Indeed, if a non-root node leaves no vertices, the intersection at its parent is empty, so the trial there is discarded and the same argument applies all the way up to the root.

\Needspace{7\baselineskip}
\begin{lem}\label{fx:rootlem}
After the trial stops at the root, we can randomly choose a colour $c$ and attempt to embed $G_s$ in that colour so that the following two bounds hold.
Let $\mathcal R$ denote success and $\varphi$ the resulting embedding on success.
For every record $\Omega=\omega$ on which $\mathcal B$ occurs, we have $\Prb(\mathcal R\mid\Omega=\omega)\ge1/2$.
Moreover, for every $A\subseteq V(G_s)$ and injection $\psi:A\to[n]$, we have
\begin{equation}\label{fx:eq13}
 \Prb\bigl(\mathcal R,\ \varphi|_A=\psi\mid\Omega=\omega\bigr)
 \le (2^{C_s}/n)^{|A|}.
\end{equation}
\end{lem}
\begin{proof}
Fix a record $\Omega=\omega$ on which $\mathcal B$ occurs, so that all probabilities below are taken only over the sample drawn to embed the root graph.
If $V(G_s)=\{x_0\}$, choose red and select $\varphi(x_0)$ uniformly from $U$.
The embedding always succeeds in this case, and the stopping condition and~\eqref{fx:rec} give
\[
 |U|\ge n2^{-2C_{s-1}-1}\ge n2^{-C_s}.
\]
If $A=\{x_0\}$, the probability of choosing the prescribed image is at most $1/|U|\le2^{C_s}/n$, and if $A=\varnothing$, both sides of~\eqref{fx:eq13} equal $1$.

Henceforth in this proof suppose that $k\ge2$.
If $s=h$, the size requirement on $U$ at stopping and the identity $C_h=2C_{h-1}+10+S$ in~\eqref{fx:rec} give
$|U|\ge n2^{-2C_{h-1}-1}\ge n2^{-C_h}R\ge R$.
Choose an $R$-element subset of $U$ uniformly at random, which must contain a monochromatic copy of $G$ since $R=R(G)$.
Choose one such embedding by a fixed rule, record its colour $c$ and restrict it to $G_h$, again with success probability $1$.

We first derive a bound that does not depend on whether the trial stops at the root.
At each layer $i<h$, the size $W$ of the vertex set in which we count red or blue cliques satisfies
\begin{equation}\label{fx:eq14}
 W\ge n2^{-2C_{i-1}-B_i-4}\ge n2^{-C_i+B_i}\ge R_i.
\end{equation}
When counting red cliques we have $W=|U|$, and when counting blue cliques we have $W\ge|U|2^{-B_i-3}$, so substituting $|U|\ge n2^{-2C_{i-1}-1}$ gives the first inequality.
The other two inequalities follow from $C_i=2C_{i-1}+2B_i+10$ and $n2^{-C_i}\ge R_i$, respectively.
The estimate in~\eqref{fx:eq14} uses only the lower bound on the size of the vertex set when we begin to compute the clique density for the colour in question.
Thus, for any $i<h$, the bound holds at every node in layer $i$ that reaches this step, even if the trial at that node is later discarded.

For $s<h$, take $i=s$ and sample an $R_s$-element subset uniformly from the set $\mathcal W$ recorded when the trial stops.
For the colour under consideration when the trial stops, we have $\rho_{t_s}<(2R_s)^{-t_s}$, and each $t_s$-clique of this colour lies in the sample with probability $\binom{R_s}{t_s}/\binom W{t_s}$.
Thus the expected total number of vertex orderings of these cliques in the sample is
\[
 \rho_{t_s} W^{t_s}\frac{\binom{R_s}{t_s}}{\binom W{t_s}}
 \le \rho_{t_s}R_s^{t_s}<2^{-t_s}\le\tfrac12.
\]
If the sample contains such a clique, the number of orderings is at least $1$, so with probability at least $1/2$ it contains no such clique.
By~\eqref{fx:asym} and $R_s=2v(2d)^{t_s}$, in this case the sample must contain a copy of $G$ in the other colour.
If the sample contains a copy of $G$ in the other colour, we choose such an embedding by a fixed rule, restrict it to $G_s$ and record its colour, and otherwise we declare failure.

To prove~\eqref{fx:eq13} for $k\ge2$, put $(\mathcal W,W,L)=(U,|U|,R)$ if $s=h$, and keep the recorded $\mathcal W$ and $W$ and set $L=R_s$ if $s<h$.
Whichever colour is chosen, if $\mathcal R$ occurs and $\varphi|_A=\psi$, then the $L$-element sample from $\mathcal W$ must contain $\psi(A)$.
If $\psi(A)\subseteq\mathcal W$ and $a=|A|\le L$, the probability that the sample contains $\psi(A)$ is
\[
 \frac{\binom{W-a}{L-a}}{\binom WL}
 =\frac{\binom La}{\binom Wa}=\prod_{j=0}^{a-1}\frac{L-j}{W-j}\le (L/W)^a.
\]
If $\psi(A)\nsubseteq\mathcal W$ or $a>L$, this probability is zero.
At the top layer we have $R/|U|\le 2^{C_h}/n$, and when the trial stops earlier, \eqref{fx:eq14} and $R_s\le2^{B_s}$ give $R_s/W\le 2^{C_s}/n$.
Thus the probability that the sample contains $\psi(A)$ is at most $(2^{C_s}/n)^a$, which also bounds the joint probability in~\eqref{fx:eq13}.
\end{proof}

\Needspace{6\baselineskip}
\subsection{Simultaneous recovery layer by layer}\label{fx:recover}

On $\mathcal R$, we recover $V_{s-1},\ldots,V_0$ in this order, using the colour $c$ of the root embedding.
For $x\in V_i$ with $i<s$, its neighbours in higher layers are its neighbours in $V(G_{i+1})$, including $x_0$ whenever $x$ is adjacent to $x_0$.
Each child retains the image of every vertex already embedded at its parent.
Layer $i$ has $b_i=2^{s-i}$ nodes for $0\le i\le s$, so $b_s=1$.
For $i<s$, these $b_i$ nodes embed $V_i$ in the same order, each choosing one image per vertex.
Distinct vertices must have distinct images along each root-to-leaf path, but different branches may reuse images.

\linehead{Choosing $\Lambda$}
For each vertex we require at least $n^{b_i}2^{-\Lambda}$ possible tuples of images before excluding previously used images.
Since $b_iD_i=D_s$, it follows from~\eqref{fx:C} that $b_iC_i\le625D_s\lambda$.
To ensure that $2D_i b_iC_i-D_i\Lambda$ in~\eqref{fx:eq27} is at most $-4D_i\Lambda/5$, set
\begin{equation}\label{fx:Lambda}
 \Lambda=10\cdot625D_s\lambda=6250D_s\lambda.
\end{equation}
Since $s\le h\le g$, $D_s\lambda\le D_h\lambda<2S$ and $n\ge R^{25000}$, we have
\begin{equation}\label{fx:bounds}
 b_iC_i\le\Lambda/10,\qquad b_i\le2^g,\qquad
 2\Lambda<25000S\le\log n,\qquad \Lambda\ge32g .
\end{equation}

\linehead{Choosing vertices and their images in each round}
We use the method of~\cite[Section~2.1 and the proof of Lemma~2.2]{DS} to choose a maximal independent set in each round and count in reverse order, embedding vertices simultaneously at the nodes of each layer.
Fix $i<s$ and write $D=D_i$, $b=b_i$ and $w=3D$.
At node $u\in[b]$, write $\mathcal W_u$ for the set from which we chose the clique of colour $c$ and $z_{u,1},\ldots,z_{u,w}$ for its first $w$ vertices in the recorded order.
Write $N_c(z)$ for the neighbourhood of $z$ in colour $c$.

We perform $w$ rounds in this layer, with round $\ell$ corresponding to position $\ell$ in each clique.
At the start of round $\ell$, denote the partial embedding at node $u$ by $\varphi_u$.
For each unembedded $x\in V_i$, let $L_\ell(x)$ consist of its neighbours in higher layers and its neighbours embedded in the first $\ell-1$ rounds of this layer.
All nodes embed the same vertices in each round, so $L_\ell(x)$ is independent of the node $u$.
We require the image of $x$ in $\mathcal W_u$ to be joined in colour $c$ to the images of these neighbours and to $z_{u,\ell+1},\ldots,z_{u,w}$, giving the candidate set
\begin{equation}\label{fx:eq18}
 A_{u,\ell}(x)=\mathcal W_u
  \cap\!\!\bigcap_{y\in L_\ell(x)}\!\!N_c(\varphi_u(y))
  \cap\!\!\bigcap_{\ell<j\le w}\!\!N_c(z_{u,j}).
\end{equation}
When $\ell=w$, the last intersection imposes no restriction.
Leaving the images already used in these sets for now, we consider all vertices satisfying
\begin{equation}\label{fx:threshold}
 \prod_{u=1}^{b}|A_{u,\ell}(x)|\ge n^b2^{-\Lambda}
\end{equation}
and examine them in a fixed order, selecting each vertex that has no neighbour among those already selected in this round.
This gives a maximal independent set, so every vertex satisfying~\eqref{fx:threshold} is selected in this round or has a neighbour that is selected.
All nodes embed the selected vertices one at a time in the same order.
When it is time to embed $x$, node $u$ removes from $A_{u,\ell}(x)$ all images used on the path from the root to $u$, including those just chosen in this round.
Each node then chooses the image of $x$ uniformly from its remaining vertices, independently of the other nodes.
If a vertex of $V_i$ remains unembedded after round $w$, recovery fails and the trial ends.
Let $\mathcal P$ be the event that we obtain a root embedding and recover all vertices, so that $\mathcal P\subseteq\mathcal R\subseteq\mathcal B$.
If $s=0$, then $\mathcal P=\mathcal R$.

\Needspace{7\baselineskip}
\begin{lem}\label{fx:13}
At the start of round $\ell$, every unembedded vertex $x\in V_i$ satisfies
\begin{equation}\label{fx:belongs}
 z_{u,\ell}\in A_{u,\ell}(x)\qquad(1\le u\le b).
\end{equation}
If $x$ is selected, let $a_{x,u}$ count the vertices of $A_{u,\ell}(x)$ still unused on the path to $u$ when we come to embed $x$.
Then
\begin{equation}\label{fx:eq20}
 \prod_{u=1}^{b}a_{x,u}\ge n^b2^{-\Lambda-1}.
\end{equation}
In particular, if we prescribe an image of $x$ at each node, then, given all choices made before embedding $x$, the probability that every node chooses its prescribed image is at most $2^{\Lambda+1}n^{-b}$.
If recovery succeeds, each root-to-leaf path yields a full embedding in colour $c$.
\end{lem}
\begin{proof}
The images a parent chooses and any vertices it passes up the tree lie in the intersection of the sets left by its children.
Thus every image inherited by $u$ lies in the set left by $u$ and is joined to $z_{u,\ell}$ in colour $c$.
For a neighbour embedded in round $r<\ell$ of this layer, the last intersection in~\eqref{fx:eq18} required its image to lie in $N_c(z_{u,\ell})$.
Since all edges of the clique have colour $c$, this proves~\eqref{fx:belongs}.

If $x$ is selected, write $A_u=A_{u,\ell}(x)$.
The other $b-1$ sets each have size at most $n$, so~\eqref{fx:threshold} gives $|A_u|\ge n2^{-\Lambda}$.
The vertices selected in this round are pairwise nonadjacent, so we need only remove from $A_u$ the at most $v$ images already used on this path.
By~\eqref{fx:bounds}, $bv2^\Lambda/n\le2^{2g-\Lambda}<1/2$, so
\[
 \prod_u a_{x,u}\ge\prod_u(|A_u|-v)
 \ge n^b2^{-\Lambda}(1-v2^\Lambda/n)^b
 \ge n^b2^{-\Lambda}(1-bv2^\Lambda/n)
 \ge n^b2^{-\Lambda-1}.
\]
Each node chooses its image independently and uniformly, so the conditional probability of obtaining all the prescribed images is at most $(\prod_u a_{x,u})^{-1}\le2^{\Lambda+1}n^{-b}$.
On each path the images are distinct, and~\eqref{fx:eq18} ensures that every edge outside the root graph has colour $c$ when its second endpoint is embedded.
\end{proof}

\Needspace{7\baselineskip}
\begin{prop}
\label{fx:14}For $i<s$ and $x\in V_i$, let $F_x$ be the event that we successfully embed the root graph and recover all of $V_{s-1},\ldots,V_{i+1}$, but $x$ remains unembedded after all $3D_i$ rounds in layer $i$.
Then
\begin{equation}\label{fx:eq21}
 \Prb(F_x)\le 2^{-D_i\Lambda/2},
 \qquad \Prb(\mathcal R\setminus\mathcal P)\le2^{g-\Lambda/2}.
\end{equation}
\end{prop}

\begin{proof}
Conditioning on the event $\mathcal B$ that the root stops may destroy the independence of the cliques chosen in one layer.
For each possible choice of rounds and images for the neighbours, we first bound the probability that the cliques satisfy the corresponding conditions and then, given the record $\Omega$ of the whole tree, bound the probability of choosing these images.
\linehead{Choosing $2D$ rounds}
Fix $x\in V_i$ and again write $D=D_i$ and $b=b_i$.
On $F_x$, for each neighbour $y$ of $x$ in the same layer, let $\sigma_y$ be the round in which we embed $y$, setting $\sigma_y=0$ if $y$ remains unembedded.
Writing $\sigma$ for this list of rounds, we see from $\deg_G(x)\le D$ and $D\le2^{g-1}$ that the number of possible values of $\sigma$ is at most
\begin{equation}\label{fx:eq22}
 (3D+1)^D\le 2^{(g+1)D}.
\end{equation}
At most $D$ of the $3D$ rounds embed any neighbours of $x$.
Let $I=I(\sigma)$ consist of the first $2D$ remaining rounds.
If $F_x$ occurs, neither $x$ nor any of its neighbours is selected in any round $\ell\in I$, so maximality of the independent set implies that $x$ fails~\eqref{fx:threshold} in each such round.
\linehead{Prescribing the images of the neighbours}
Let $T$ consist of all neighbours of $x$ in higher layers and all neighbours in the same layer with $\sigma_y>0$.
For $y\in T$, let $j(y)$ be the layer where we choose its images, with $j(y)=s$ if $y\in V(G_s)$ and $y\in V_{j(y)}$ otherwise.
For each $y\in T$, prescribe a vertex as the image of $y$ at each node of layer $j(y)$ and denote all these images by $\xi$.
The number of images to prescribe is
\begin{equation}\label{fx:eq23}
 \nu=\nu(\sigma)=\sum_{y\in T}b_{j(y)} .
\end{equation}
Descendants inherit these images with no further choices, so for fixed $\sigma$ there are at most $n^\nu$ choices of $\xi$.
\linehead{Counting in reverse order of position}
Fix $\sigma,\xi$ and a colour $c$, without requiring the trial to realise these rounds, images or colour.
In~\eqref{fx:eq18}, take $L_\ell(x)$ to consist of all neighbours in higher layers and those in the same layer with $0<\sigma_y<\ell$.
Replace $\varphi_u(y)$ by the image prescribed by $\xi$ for $y$ at the node in layer $j(y)$ on the path from the root to $u$, and denote the resulting set by $A^c_{u,\ell}$.
Let $H_c$ be the event that every node in layer $i$ has sampled a clique of colour $c$ and that, for every $\ell\in I$, the two conditions
\begin{equation}\label{fx:eq24}
 \prod_{u=1}^b|A^c_{u,\ell}|<n^b2^{-\Lambda},
 \qquad z_{u,\ell}\in A^c_{u,\ell}\quad(1\le u\le b)
\end{equation}
hold simultaneously.
For fixed $\sigma,\xi,c$, the record $\Omega$ determines $H_c$.

In estimating the conditional probability of $H_c$ below, we condition only on the outcomes in layers of index less than $i$ and the outcomes in the current layer before the cliques of colour $c$ are chosen.
If $c$ is blue, these outcomes include the red cliques already chosen in this layer and the orderings of their vertices.
If any node fails to reach the step of choosing a clique of colour $c$, then $H_c$ cannot occur.
Otherwise the sets $\mathcal W_u$ and the clique sizes are fixed, and the nodes independently choose and order their cliques, which we count even if the trial is later discarded.

To apply Lemma~\ref{fx:4}, we first enumerate the possible entries at positions outside $I$ in each clique and then, in decreasing order of $\ell\in I$, determine the vertices in position $\ell$ in all the cliques.
This enumeration is only for counting and does not enter the conditioning for $H_c$.
The entries after position $\ell$ are now known and $\xi$ prescribes the neighbours' images, so~\eqref{fx:eq18} determines each $A^c_{u,\ell}$.
If $\prod_u|A^c_{u,\ell}|\ge n^b2^{-\Lambda}$, then~\eqref{fx:eq24} fails, and otherwise we must choose each $z_{u,\ell}$ from $A^c_{u,\ell}$, giving fewer than $n^b2^{-\Lambda}$ choices in this round.
Set $W_u=|\mathcal W_u|$ and apply Lemma~\ref{fx:4} with $a=2D$ and $H_\ell=n^b2^{-\Lambda}$ at every step.
Since~\eqref{fx:eq14} gives $2^{B_i}/W_u\le 2^{C_i}/n$, the conditional probability of $H_c$ is at most
\[
 \left(n^b2^{-\Lambda}\prod_{u=1}^b\frac{2^{B_i}}{W_u}\right)^{2D}
 \le\left(n^b2^{-\Lambda}(2^{C_i}/n)^b\right)^{2D}
 =2^{2D(bC_i-\Lambda)}.
\]
Averaging over the outcomes on which we conditioned and summing over both colours gives
\begin{equation}\label{fx:eq25}
 H=H_{\mathrm{red}}\cup H_{\mathrm{blue}},\qquad
 \Prb(H)\le 2^{1+2D(bC_i-\Lambda)} .
\end{equation}

\linehead{Probability that all nodes choose the prescribed images}
Let $M_\xi$ be the event that $\mathcal R$ occurs and every $y\in T$ has the image prescribed by $\xi$ at each node in layer $j(y)$.
This event places no restriction on the rounds in which we embed these neighbours.
Fix $\Omega=\omega$ and put $r=|T\cap V(G_s)|$.
If the root does not stop or the prescribed images of these $r$ neighbours in the root graph are not distinct, then $M_\xi$ is impossible.
Otherwise, by~\eqref{fx:eq13}, the conditional probability of embedding the root graph successfully with these $r$ prescribed images is at most $(2^{C_s}/n)^r$.
For each remaining $y\in T$, when we come to embed $y$, Lemma~\ref{fx:13} bounds the probability that all nodes choose the prescribed images by $2^{\Lambda+1}n^{-b_{j(y)}}$, given all previous choices.

At any step after the root embedding, let $J$ consist of the vertices of $T$ still to be embedded.
By induction on the total number of unembedded vertices, the probability of obtaining all prescribed images for $J$, given the choices so far, is at most $\prod_{y\in J}2^{\Lambda+1}n^{-b_{j(y)}}$.
If the trial has ended, this probability is $1$ when $J=\varnothing$ and $0$ otherwise.
If the trial continues, the choices so far determine which vertex we embed next.
If this vertex is $y\in J$, multiply the bound for $y$ by the inductive bound for $J\setminus\{y\}$.
If it lies outside $J$, averaging over this step leaves the inductive bound for $J$ unchanged.
Using~\eqref{fx:eq23}, $C_s\le\Lambda$ and $|T|\le D$, we obtain
\begin{equation}\label{fx:eq26}
 \begin{aligned}
 \Prb(M_\xi\mid\Omega=\omega)
 &\le (2^{C_s}/n)^r
    \prod_{y\in T\setminus V(G_s)}\bigl(2^{\Lambda+1} n^{-b_{j(y)}}\bigr)\\
 &=n^{-\nu}2^{rC_s+(|T|-r)(\Lambda+1)}
 \le n^{-\nu}2^{D(\Lambda+1)} .
 \end{aligned}
\end{equation}

\linehead{Summing over rounds and images}
Since $H$ is determined by $\Omega$, it follows from~\eqref{fx:eq26} that
\[
 \Prb(H\cap M_\xi)
 =\E\bigl[\ind_H\Prb(M_\xi\mid\Omega)\bigr]
 \le\Prb(H)n^{-\nu}2^{D(\Lambda+1)}.
\]
If $F_x$ occurs, take $\sigma,\xi$ to be the actual rounds and images.
Then $A^c_{u,\ell}=A_{u,\ell}(x)$, so maximality and~\eqref{fx:belongs} imply that both $H_c$ for the actual colour $c$ and $M_\xi$ occur.
For each fixed $\sigma$, summing over at most $n^\nu$ choices of $\xi$ cancels the factor $n^{-\nu}$ above.
By~\eqref{fx:eq22} and~\eqref{fx:eq25},
\begin{align}
 \Prb(F_x)
 &\le\sum_{\sigma} n^\nu\,2^{1+2D(bC_i-\Lambda)}
                  n^{-\nu}2^{D(\Lambda+1)}\notag\\
 &\le2^{(g+1)D+1+2D(bC_i-\Lambda)+D(\Lambda+1)}\notag\\
 &\le 2^{D(g+3-4\Lambda/5)}\le 2^{-D\Lambda/2}.\label{fx:eq27}
\end{align}
The last line uses $bC_i\le\Lambda/10$ and then $g+3\le3\Lambda/10$.
If $\mathcal R\setminus\mathcal P$ occurs, then the first layer in which recovery fails contains a vertex $x$ for which $F_x$ occurs.
Since $D_i\ge1$ and $v\le2^g$,
\[
 \Prb(\mathcal R\setminus\mathcal P)
 \le\sum_{i<s}\sum_{x\in V_i}\Prb(F_x)
 \le\sum_{i<s}|V_i|2^{-D_i\Lambda/2}
 \le2^{g-\Lambda/2}.\qedhere
\]
\end{proof}

\Needspace{13\baselineskip}
\subsection{Counting full embeddings that extend a root embedding}\label{fx:count}

Fix a pair $(c,\varphi)$ chosen with positive probability in the trial, where $c$ is the colour and $\varphi$ is the root embedding.
Let $p(c,\varphi)$ denote the conditional probability of successful recovery given the pair $(c,\varphi)$.
Let $Z_{c,\varphi}$ count all extensions of $\varphi$ to full embeddings of $G$ in colour $c$, so that
\[
 Z_{c,\varphi}
 =\bigl|\{f\in\mathcal I_c(G):f|_{V(G_s)}=\varphi\}\bigr|.
\]
\Needspace{7\baselineskip}
\begin{cor}\label{fx:sync}
For each such $(c,\varphi)$,
\begin{equation}\label{fx:fixedroot}
 Z_{c,\varphi}\ge p(c,\varphi)n^{v-k}2^{-L},
 \qquad L=\sum_{i<s}|V_i|\frac{\Lambda+1}{b_i}.
\end{equation}
\end{cor}
\begin{proof}
If $k=v$, there are no vertices to restore, so $L=0$ and $p(c,\varphi)=Z_{c,\varphi}=1$.
For $k<v$, apply Theorem~\ref{sync} with $\varphi_0=\varphi$ and with $\mathcal F$ the set of $Z_{c,\varphi}$ embeddings above.
First sample the record $\Omega$ from its conditional distribution given $(c,\varphi)$, and then restore the layers as in Section~\ref{fx:recover}.

For each $x\in V_i$ with $i<s$, take $D=\{x\}$ and $b_D=b_i$.
Whatever the order of choosing images within a layer, folding the vertices one by one in reverse order always leaves $x_0$ in the remaining graph, so every step satisfies the isomorphism condition in Definition~\ref{fold}.
Given the choices so far, the probability that node $u$ chooses a specified image for $x$ is $1/a_{x,u}$ or $0$, so we may take $a_{D,u}(\psi)=a_{x,u}$ in~\eqref{coordinate}.
If any vertices remain unembedded at the end of a layer, take the first in the fixed order and declare this step a failure.
No image is chosen at this step, so we may take $a_{D,u}(\psi)=1$ for all $u,\psi$.

As in the binary tree example in Section~\ref{sec:preliminaries}, choose a leaf uniformly and independently of the trial.
Along the path from the root to this leaf, use the images chosen by the node at level $i$ for all vertices of $V_i$.
Each node at level $i$ has $2^i$ leaves below it, so the path passes through any specified node at that level with probability $2^i/2^s=1/b_i$.
This verifies the condition on the distribution of indices in Theorem~\ref{sync}, which allows the indices at different levels to be dependent.

By Lemma~\ref{fx:13}, on success every path gives an embedding in $\mathcal F$.
For each $x\in V_i$, inequality~\eqref{fx:eq20} gives $\prod_{u=1}^{b_i}a_{x,u}\ge n^{b_i}2^{-\Lambda-1}$, so the left-hand side of~\eqref{budget} satisfies
\begin{equation}\label{fx:layerbudget}
 \sum_{i<s}\sum_{x\in V_i}\frac1{b_i}
 \log_2\frac{n^{b_i}}{\prod_{u=1}^{b_i}a_{x,u}}
 \le\sum_{i<s}|V_i|\frac{\Lambda+1}{b_i}=L.
\end{equation}
In Theorem~\ref{sync}, the order $N$ of the host graph, the number of vertices to be restored and the success probability are $n$, $v-k$ and $p(c,\varphi)$, respectively, so~\eqref{count} gives~\eqref{fx:fixedroot}.
\end{proof}

\Needspace{7\baselineskip}
\begin{prop}\label{fx:15}
We can choose a set $\Phi$ of distinct embeddings of the root graph and a colour $c(\varphi)$ for each $\varphi\in\Phi$ such that
\begin{equation}\label{fx:eq29}
 |\Phi|\ge\tfrac14(n2^{-C_s})^k,\qquad
 Z_{c(\varphi),\varphi}\ge\tfrac12 n^{v-k}2^{-L}.
\end{equation}
\end{prop}
\begin{proof}
Given the event $\mathcal B$ that the root stops, average the success probability in Lemma~\ref{fx:rootlem} over the conditional distribution of $\Omega$.
Since $\mathcal R\subseteq\mathcal B$, we can use Propositions~\ref{fx:stopprop} and~\ref{fx:14} to bound $\Prb(\mathcal B)$ and $\Prb(\mathcal R\setminus\mathcal P)$, respectively, obtaining
\begin{equation}\label{fx:relative}
 \Prb(\mathcal R\mid\mathcal B)\ge\tfrac12,\qquad
 \Prb(\mathcal R\setminus\mathcal P\mid\mathcal B)
 =\frac{\Prb(\mathcal R\setminus\mathcal P)}{\Prb(\mathcal B)}
 \le 2^{g+C_s-\Lambda/2}\le\tfrac18 .
\end{equation}
Here~\eqref{fx:C} and~\eqref{fx:Lambda} give $C_s\le\Lambda/10$, so $\Lambda\ge32g$ in~\eqref{fx:bounds} gives $g+C_s-\Lambda/2\le g-2\Lambda/5\le-3$.

In what follows we condition on $\mathcal B$ and let $\beta$ be the probability of choosing a pair $(c,\varphi)$ with $p(c,\varphi)<1/2$.
For such a pair the root graph has been embedded and recovery fails with probability $1-p(c,\varphi)>1/2$.
Thus $\beta/2\le\Prb(\mathcal R\setminus\mathcal P\mid\mathcal B)\le1/8$ and hence $\beta\le1/4$.
By~\eqref{fx:relative}, the probability of choosing a pair with $p(c,\varphi)\ge1/2$ is at least $1/2-\beta\ge1/4$.

Let $\Phi$ be the set of these root embeddings, counting each map only once even if it occurs in both colours.
Take $A=V(G_s)$ in~\eqref{fx:eq13} and average over the conditional distribution of $\Omega$ given $\mathcal B$.
Since~\eqref{fx:eq13} specifies no colour, the probability of choosing any given map in either colour is at most $(2^{C_s}/n)^k$.
Thus $|\Phi|(2^{C_s}/n)^k\ge1/4$, proving the first bound.
For each $\varphi\in\Phi$, fix a colour $c=c(\varphi)$ for which $p(c,\varphi)\ge1/2$.
Corollary~\ref{fx:sync} gives $Z_{c,\varphi}\ge p(c,\varphi)n^{v-k}2^{-L}\ge\tfrac12 n^{v-k}2^{-L}$.
\end{proof}

\Needspace{6\baselineskip}
\subsection{Summing over the layers and the lower bound on multiplicity}\label{fx:sum}

\Needspace{5\baselineskip}
\begin{proof}[Proof of Theorem~\ref{fx:16}]
\setlength{\abovedisplayskip}{5pt plus 2pt minus 2pt}
\setlength{\belowdisplayskip}{5pt plus 2pt minus 2pt}
\setlength{\belowdisplayshortskip}{4pt plus 2pt minus 1pt}
By Sections~\ref{fx:isolates} and~\ref{fx:fold}, it suffices to consider the case where $G$ has no isolated vertices and $S>\lambda$.
Each full embedding restricts to a unique map on $V(G_s)$, so we count it at most once even when we choose different colours for different root embeddings.
Grouping embeddings by their restrictions as in the proof of Theorem~\ref{fiber}, we sum over the root embeddings in Proposition~\ref{fx:15} and substitute the two lower bounds in~\eqref{fx:eq29} to obtain
\[
 Z_G(\zeta)\ge\sum_{\varphi\in\Phi} Z_{c(\varphi),\varphi}
 \ge \tfrac14(n2^{-C_s})^k\cdot\tfrac12 n^{v-k}2^{-L}
 = n^v2^{-kC_s-L-3}.
\]
Here the two factors in $2^{-3}=\tfrac14\cdot\tfrac12$ come from the number of root embeddings and the number of extensions per root embedding, respectively.
By~\eqref{fx:Lambda} and $b_iD_i=D_s$, the contribution of each $x\in V_i$ with $i<s$ to $L$ is
\[
 \frac{\Lambda+1}{b_i}=6250D_i\lambda+\frac{1}{b_i}.
\]
By~\eqref{fx:C}, the contribution of each root vertex satisfies $C_s\le625D_s\lambda\le3125D_s\lambda$, so $kC_s\le6250\lambda\cdot kD_s/2$.
Using~\eqref{fx:eq8} and $\sum_{i<s}|V_i|/b_i\le\sum_{i<s}|V_i|=v-k$, we obtain
\begin{align*}
 \log\frac{n^v}{Z_G(\zeta)}
 &\le kC_s+L+3\\
 &\le 6250\lambda\left(\frac{kD_s}{2}+\sum_{i<s}D_i|V_i|\right)
        +\sum_{i<s}\frac{|V_i|}{b_i}+3\\
 &\le 25000E\lambda+v+3\le25001E\lambda .
\end{align*}
The last step uses $E\ge2$ and $\lambda>4$, which give $v+3\le2E+3<4E<E\lambda$.
Since $n^v\ge v!\binom nv$, this proves~\eqref{fx:eq30}, and dividing by $a(G)$ gives the lower bound on the number of monochromatic copies.
\end{proof}

\Needspace{5\baselineskip}
\begin{proof}[Proof of Theorem~\ref{fx:17}]
\setlength{\abovedisplayskip}{5pt plus 2pt minus 2pt}
\setlength{\belowdisplayskip}{5pt plus 2pt minus 2pt}
\setlength{\belowdisplayshortskip}{4pt plus 2pt minus 1pt}
Fix $G$.
For $n\ge R(G)^{25000}$, dividing~\eqref{fx:eq30} by $v!\binom nv$ and minimising over $\zeta$ gives $C(G;n)\ge2^{-25001E\lambda}$.
Letting $n\to\infty$ and using~\eqref{fx:eq1} yields the lower bound in~\eqref{fx:eq32}.

Colour each edge of $K_n$ independently red or blue with equal probability.
For a fixed injection the $E$ edges of $G$ have distinct images, so the probabilities of an all-red copy and an all-blue copy are each $2^{-E}$, giving a monochromatic copy with probability $2^{1-E}$.
Summing over all injections gives
\[
 \E Z_G(\zeta)=v!\binom nv\,2^{1-E}.
\]
The minimum is at most the mean, so $C(G;n)\le2^{1-E}$.
Letting $n\to\infty$ gives the upper bound in~\eqref{fx:eq32}.

Since $d\le E$, every graph with $E$ edges satisfies
\[
 25001\lambda\le25001\bigl(\lceil\log(2E)\rceil+\log^2(2+E)\bigr)
 =O(\log^2 E).
\]
For every $\varepsilon>0$, since $\log^2 E=o(E^\varepsilon)$, we can choose $E_0$ depending only on $\varepsilon$ so that $25001\lambda\le E^\varepsilon$ whenever $E\ge E_0$.
Then~\eqref{fx:eq32} gives
\[
 E-1\le\log(1/C(G))\le25001E\lambda\le E^{1+\varepsilon}.
\]
Thus $C(G)\ge2^{-E^{1+\varepsilon}}$, proving Conjecture~\ref{conj:fox}.
Taking logarithms once more and dividing by $\log E$ gives
\[
 \frac{\log(E-1)}{\log E}\le
 \frac{\log\log(1/C(G))}{\log E}\le1+\varepsilon.
\]
The left-hand side tends to $1$, $\varepsilon$ is arbitrary and $E_0$ is independent of the structure of the graph, so $C(G)=2^{-E^{1+o(1)}}$ uniformly over all graphs with $E$ edges.
\end{proof}

\Needspace{15\baselineskip}
\begingroup
\small
\phantomsection

\endgroup

\end{document}